\documentclass[11pt,a4paper,leqno]{amsart}
\usepackage[T1]{fontenc}
\usepackage{lmodern}
\usepackage{mathtools,amssymb,booktabs,microtype}
\usepackage{longtable}
\usepackage[left=27mm,right=27mm,top=28mm,bottom=28mm]{geometry}
\usepackage[hidelinks,pagebackref,bookmarksnumbered]{hyperref}
\hypersetup{pdftitle={Explicit Formulas for Fourier Coefficients of Weight-Two Cusp Forms of Square Level},pdfauthor={Yifan Luo, Tianze Wang, Haigang Zhou}}
\renewcommand*{\backref}[1]{}
\renewcommand*{\backrefalt}[4]{\ifcase#1\or\space(Cited on page~#2.)\else\space(Cited on pages~#2.)\fi}
\makeatletter
\renewcommand{\@biblabel}[1]{#1.}
\AtBeginDocument{\begingroup\small\check@mathfonts\endgroup}
\makeatother

\newtheorem{theorem}{Theorem}[section]
\newtheorem{proposition}[theorem]{Proposition}
\newtheorem{lemma}[theorem]{Lemma}
\newtheorem{corollary}[theorem]{Corollary}
\theoremstyle{remark}
\newtheorem{remark}{Remark}
\numberwithin{equation}{section}
\DeclareMathOperator{\Tr}{Tr}
\DeclareMathOperator{\Aut}{Aut}
\DeclareMathOperator{\SL}{SL}
\DeclareMathOperator{\diag}{diag}
\newcommand{\Z}{\mathbb Z}
\newcommand{\Q}{\mathbb Q}
\newcommand{\C}{\mathbb C}
\newcommand{\PP}{\mathbb P}
\newcommand{\HH}{\mathfrak H}
\newcommand{\SN}[1]{\mathcal S_{#1}^{\mathrm{new}}}
\newcommand{\Sold}{S_2^{\mathrm{old}}}
\newcommand{\Snew}{S_2^{\mathrm{new}}}
\newcommand{\Fclass}{F_{N_1,N_2}}
\newcommand{\HN}{H^{(N_1,N_2)}}
\newcommand{\Fold}{F_{\mathrm{old}}}
\begin{document}
\title[Explicit formulas for Fourier coefficients]{Explicit formulas for Fourier coefficients of\\
weight-two cusp forms of square level}
\date{}
\subjclass[2020]{11F30, 11F11, 11F72, 11E41}
\keywords{Fourier coefficients, weight-two newforms, modified Hurwitz class numbers,
Eichler--Selberg trace formula, divisor sums, Euler's totient function}
\author[Yifan Luo, Tianze Wang and Haigang Zhou]{Yifan Luo$^{1}$, Tianze Wang$^{1,2}$ and Haigang Zhou$^{3}$}

\address{$^{1}$Institute of Mathematics, Henan Academy of Sciences, Zhengzhou, China, 450046}
\email{kotori@hnas.ac.cn}

\address{$^{2}$School of Mathematics and Statistics, North China University of Water Resources and Electric Power, Zhengzhou, China, 450046}
\email{wtz@ncwu.edu.cn}

\address{$^{3}$School of Mathematical Sciences, Tongji University, Shanghai, China, 200092}
\email{haigangz@tongji.edu.cn}

\begin{abstract}
Let $f$ be a normalized weight-two newform of square primitive level
$N$ and trivial character. For every coprime factorization $N=N_1N_2$
and every $n\geq1$, we express $a_n(f)$ as a finite linear combination
of values of the modified Hurwitz class number $\HN$, the divisor sum
$\sigma_1$ and Euler's totient function $\varphi$.
The coefficients in this linear combination lie in the coefficient
field of $f$. In the Eichler--Selberg trace formula, the positive-index
class numbers come from the elliptic terms, the endpoint contributions
from scalar matrices, and the totient factors from the cusps.
The resulting cusp form has projection onto the newspace equal to
twice the sum of all normalized newforms of primitive level $N$ and
trivial character. Hecke operators away from $N$ then recover $f$.
\end{abstract}
\maketitle
\markboth{WEIGHT-TWO CUSP FORMS OF SQUARE LEVEL}{EXPLICIT FORMULAS FOR FOURIER COEFFICIENTS}

\section{Introduction}\label{sec:intro}

Let $q=e^{2\pi i\tau}$ for $\tau$ in the upper half-plane $\HH$.
Of the two normalized weight-two newforms of primitive level $144$
and trivial character, let $f=\sum_{n\geq1}a_n(f)q^n$ be the one
with $a_7(f)=4$. For every $n\geq1$ with $(n,6)=1$, we have
\begin{equation}\label{eq:opening}
\begin{aligned}
 16a_n(f)
 ={}&48\sigma_1(n)
    -\sum_{(k,\lambda)}\lambda\sum_{r^2\leq4k}H^{(16,9)}(4k-r^2)\\
 &-\sum_{(k,\lambda)}\lambda\Biggl[
    2\varphi(4)\sum_{\substack{ab=k\\4\mid a-b}}\min(a,b)
    +\varphi(12)\sum_{\substack{ab=k\\12\mid a-b}}\min(a,b)
    \Biggr].
\end{aligned}
\end{equation}
Both outer sums range over the pairs
\[
 (k,\lambda)\in\{(n,2),\ (7n,1),\ (n/7,7),\ (13n,1),\ (n/13,13)\}
\]
for which $k$ is an integer. If $(n,6)>1$, then $a_n(f)=0$.

Here $\sigma_1(n)=\sum_{d\mid n}d$, $\varphi$ is Euler's totient
function, and $H^{(16,9)}$ is the modified Hurwitz class number
defined in Section~\ref{sec:class}. Throughout the paper, $r$ runs
over integers and $ab=k$ runs over ordered pairs of positive
integers. In particular, the class-number sum in \eqref{eq:opening}
includes both endpoints when $k$ is a square.

The factor $\min(a,b)$ already occurs in the Kronecker--Hurwitz
class number relation. With $H(0)=-1/12$, we have
\[
      \sum_{r^2\leq 4k}H(4k-r^2)
             =2\sigma_1(k)-\sum_{ab=k}\min(a,b).
\]
This is the weight-two trace formula at level one. At higher level
the contribution of a factorization $ab=k$ depends on the cusps
fixed by the Hecke correspondence. Their number accounts for
Euler's totient function in the general formula below.

Write $S_2(N)=S_2(\Gamma_0(N))$ with trivial character. Let
$\Sold(N)$ be the subspace spanned by the images of cusp forms
from proper divisor levels under the degeneracy maps, and let
$\Snew(N)$ be its Petersson orthogonal complement. We write
$\SN{N}$ for the set of normalized newforms of primitive level $N$,
counting distinct Galois conjugates separately. Let
\[
        g=\sum_{f\in\SN{N}} f,\qquad
        [q^n]g=\Tr(T_n\mid\Snew(N)).
\]
For $(m,N)=1$ we have $[q^n]T_mg=\sum_{f\in\SN{N}}a_m(f)a_n(f)$.
The eigensystems away from $N$ distinguish the summands.
We shall construct a cusp form with newspace projection $2g$.

For nonsquare levels, Luo, Wang and Zhou specialize a Jacobi theta
average at $z=0$ and subtract its Eisenstein part
\cite[(3.15) and Theorem~3.5]{LWZ}. Writing $N_1=w^2N_0$ with
$N_0$ squarefree, they require $\mu(N_0)=-1$ so that the
quaternion algebra is definite \cite[(1.2)]{LWZ}. Moving
an exact even power of a prime from $N_1$ to $N_2$ preserves
the newspace projection \cite[Lemma~4.2]{LWZ}.

Fix positive integers $N_1,N_2$ and $s$ satisfying
\begin{equation}\label{eq:level}
          (N_1,N_2)=1,\qquad N=N_1N_2=s^2,\qquad s\geq2 .
\end{equation}
Then $N_1=u^2$, $N_2=v^2$ and $s=uv$. In particular $N_0=1$,
so the quaternion algebra is $M_2(\Q)$ and its norm is indefinite.
Proposition~\ref{prop:specialization} shows that no holomorphic
modular form of weight two on $\Gamma_0(N)$ can have $n$th Fourier
coefficient $\sum_{r^2\leq4n}\HN(4n-r^2)$ for every $n$ prime to $N$. The correction comes from the cusp terms in the
Eichler--Selberg trace formula for $\Gamma_0(L)$ \cite{Hij}
at the levels $L\mid N$.

Put $\psi(L)=L\prod_{p\mid L}(1+p^{-1})$. We use the $\delta=1$
normalization of $\HN$ in \cite[Section~2.1]{LWZ}. Since $N_0=1$,
the value at zero in \cite[(2.4)]{LWZ} becomes
\begin{equation}\label{eq:H0}
         \HN(0)=-\frac{N}{12}
   \prod_{p\mid N_1}(1-p^{-1})\prod_{p\mid N_2}(1+p^{-1})=-\frac{\varphi(N_1)\psi(N_2)}{12}.
\end{equation}
For each positive integer $k$ prime to $N$, define
\begin{equation}\label{eq:b}
 \begin{aligned}
 b(k)={}&2\sigma_1(k)-\sum_{r^2\leq4k}\HN(4k-r^2)\\
        &-\sum_{c\mid N_2}\varphi\bigl(u\gcd(c,N_2/c)\bigr)
             \sum_{\substack{ab=k\\u\gcd(c,N_2/c)\mid a-b}}\min(a,b).
 \end{aligned}
\end{equation}
We set $b(x)=0$ unless $x$ is a positive integer prime to $N$, and put
\[
                 F=\Fclass=\sum_{k\geq1}b(k)q^k.
\]

\begin{theorem}\label{thm:F}
For every pair satisfying \eqref{eq:level}, we have $\Fclass\in S_2(N)$ and
\[
            \Fclass=2\sum_{f\in\SN{N}}f+\Fold,
                       \qquad \Fold\in\Sold(N).
\]
\end{theorem}

In particular, the projection onto the newspace is independent
of the pair. Whenever $\SN{N}$ is nonempty, this projection is
nonzero since $[q]g=\dim\Snew(N)$. We shall recover an individual
summand $2f$ directly from $F$.

For $(m,N)=1$ we normalize $T_m$ by
\[
                [q^n]T_mh=\sum_{d\mid(m,n)}d\,[q^{mn/d^2}]h.
\]
On the rational cyclic space
\[
            W=\operatorname{span}_{\Q}\{T_mF:(m,N)=1\}
\]
choose a \emph{separating operator} $T$, a finite integral linear
combination of the $T_m$ with $(m,N)=1$ whose characteristic
polynomial on $W$ is squarefree. Such a choice can be made using finitely many
coefficients of \eqref{eq:b}, as explained in
Section~\ref{sec:separation}. Put
\[
   P(X)=\det(XI_W-T|_W),\qquad
   Q_\alpha(X)=P(X)/(X-\alpha)\quad\text{for }P(\alpha)=0.
\]
Fix an expression for $T$. By Hecke multiplication write
\[
       Q_\alpha(T)=\sum_{\substack{m\geq1\\(m,N)=1}}c_{\alpha,m}T_m
\]
with only finitely many nonzero terms.

\begin{theorem}\label{thm:coeff}
Let $(N_1,N_2)$ satisfy \eqref{eq:level} and let
$f=\sum_{n\geq1}a_n(f)q^n\in\SN{N}$. Write $\alpha_f$ for the
eigenvalue of $T$ on $f$. Then $\alpha_f$ is a simple root of $P$,
and $\Q(\alpha_f)$ is the coefficient field $K_f=\Q(a_n(f):n\geq1)$.
For every $n\geq1$,
\begin{equation}\label{eq:coeff}
 a_n(f)=\frac{[q^n]Q_{\alpha_f}(T)F}{2Q_{\alpha_f}(\alpha_f)}
       =\frac{1}{2Q_{\alpha_f}(\alpha_f)}
          \sum_{\substack{m\geq1\\(m,N)=1}}c_{\alpha_f,m}
                     \sum_{d\mid(m,n)}d\,b(mn/d^2).
\end{equation}
Here $b(k)$ is given by \eqref{eq:b}. The
coefficients $c_{\alpha_f,m}$ lie in $K_f$ and are independent of $n$.
In particular $a_n(f)$ is a finite $K_f$-linear combination of values
of $\HN$, $\sigma_1$ and $\varphi$.
\end{theorem}

Although some roots of $P$ may arise from oldforms,
\eqref{eq:coeff} recovers $f$ from $\alpha_f$ without
decomposing $\Fold$. For $(n,N)>1$, the sum in
\eqref{eq:coeff} vanishes term by term, since
$(mn/d^2,N)=(n,N)$ whenever $d\mid(m,n)$ and $(m,N)=1$.

Section~\ref{sec:class} identifies the class numbers in the elliptic
term. Section~\ref{sec:trace} combines the traces at the levels
$N/d$ for $d\mid N_1$ and evaluates the resulting cusp sum.
Section~\ref{sec:projection} proves Theorem~\ref{thm:F},
determines when $\Fclass$ vanishes (Corollary~\ref{cor:nonzero})
and treats the specialization at $z=0$. Section~\ref{sec:separation}
deduces Theorem~\ref{thm:coeff} as in \cite[Section~5]{LWZ}.
Section~\ref{sec:example} gives formulas for both newforms
of level $144$ and proves \eqref{eq:opening}.

\section{Modified Hurwitz class numbers}\label{sec:class}

\subsection{Prime powers}
We use the $\delta=1$ normalization of \cite[Definition~5.1 and Table~3, pp.~21--22]{LWZG}
in the form given in \cite[Section~2.1]{LWZ}. If $-D<0$ is a discriminant,
$H(D)$ counts the proper classes of positive definite integral binary
quadratic forms $Q$ of discriminant $-D$, including imprimitive forms,
with weight $2/|\Aut(Q)|$. Here $\Aut(Q)$ is taken in $\SL_2(\Z)$.
Thus $H(3)=1/3$ and $H(4)=1/2$. For coprime positive integers $A,B$ with $A$ a square, we have
\[
       H^{(1,1)}=H,\qquad H^{(A,B)}(0)=-\frac{\varphi(A)\psi(B)}{12}.
\]
All class numbers are zero at nonintegral arguments and at positive
arguments congruent to $1$ or $2$ modulo $4$.

For a nonnegative integer $D$ and a prime $p\nmid AB$, put
$\chi=\bigl(\frac{-D}{p}\bigr)$, with the Kronecker symbol at $2$. The prime-power recursions of
\cite[Section~2.3]{LWZ} hold for all coprime pairs.
Separating the first terms in
\cite[Theorem~2.2, (2.5), (2.6) and (2.8)]{LWZ} gives
\begin{align}
 H^{(p^j A,B)}(D)
    &=(\chi^2-\chi)H^{(A,B)}(D)
       +\frac{\varphi(p^{j})}{\varphi(p^{j-2})}
          H^{(p^{j-2}A,B)}(D/p^2),\label{eq:minus}\\
 H^{(A,p^j B)}(D)
    &=(\chi^2+\chi)H^{(A,B)}(D)
       +\frac{\psi(p^{j})}{\psi(p^{j-2})}
          H^{(A,p^{j-2}B)}(D/p^2),\label{eq:plus}
\end{align}
for even $j\geq2$ in \eqref{eq:minus} and all $j\geq2$ in
\eqref{eq:plus}. For the pair $(A,pB)$, the calculation in
\cite[proof of Lemma~4.2, p.~22]{LWZ} uses only the local factors
and the conductor formula. It gives
\begin{equation}\label{eq:one}
 H^{(A,pB)}(D)=(1+\chi)H^{(A,B)}(D)+pH^{(A,B)}(D/p^2).
\end{equation}
These formulas include $D=0$. At $p=2$ and $D>0$, a term at $D/4$
can occur only if $-D/4$ is a discriminant.

\subsection{Moving even prime powers}

The recursions \eqref{eq:minus}--\eqref{eq:one} allow us
to move even prime powers from the first parameter to the
second. Since $N_1$ is a square, successive applications
of this procedure express $\HN$ as a linear combination
of class numbers of the form $H^{(1,L)}$ with $L\mid N$.

Let $\omega(d)$ and $\Omega(d)$ count prime factors without
and with multiplicity, respectively.

\begin{lemma}\label{lem:switchH}
For every pair satisfying \eqref{eq:level} and every
integer $D\geq0$, we have
\begin{equation}\label{eq:switchH}
 \HN(D)=\sum_{d\mid N_1}(-1)^{\Omega(d)}2^{\omega(d)}
                  H^{(1,N/d)}(D).
\end{equation}
\end{lemma}

\begin{proof}
We first establish the class-number identity used in
\cite[proof of Lemma~4.2, p.~22]{LWZ}. Although that lemma
concerns cusp forms attached to definite pairs, the identity
itself follows from \eqref{eq:minus}--\eqref{eq:one}.
Let $(A,B)=1$ with $A$ a square and let $p\nmid AB$
be a prime. For every $e\geq1$, we have
\begin{equation}\label{eq:switchHp}
\begin{aligned}
 H^{(p^{2e}A,B)}(D)
 ={}&H^{(A,p^{2e}B)}(D)\\
 &+2\sum_{i=1}^{2e}(-1)^i
          H^{(A,p^{2e-i}B)}(D).
\end{aligned}
\end{equation}
We proceed by induction on $e$. For $e=1$, it follows
from \eqref{eq:plus} and \eqref{eq:one} that
\[
\begin{aligned}
 &H^{(A,p^2B)}(D)-2H^{(A,pB)}(D)+2H^{(A,B)}(D)\\
 &\quad=(\chi^2+\chi)H^{(A,B)}(D)
             +p(p+1)H^{(A,B)}(D/p^2)\\
 &\qquad\quad-2(1+\chi)H^{(A,B)}(D)
             -2pH^{(A,B)}(D/p^2)+2H^{(A,B)}(D)\\
 &\quad=(\chi^2-\chi)H^{(A,B)}(D)
             +p(p-1)H^{(A,B)}(D/p^2)\\
 &\quad=H^{(p^2A,B)}(D),
\end{aligned}
\]
where the last equality follows from \eqref{eq:minus}.

Suppose that $e\geq2$ and that \eqref{eq:switchHp}
holds for $e-1$. Applying \eqref{eq:plus} to the terms
with $0\leq i\leq2e-2$ on the right-hand side of
\eqref{eq:switchHp}, we observe that
\[
 1+2\sum_{i=1}^{2e-2}(-1)^i=1
\]
and
\[
 \frac{\psi(p^j)}{\psi(p^{j-2})}
 =
 \begin{cases}
 p(p+1),&j=2,\\
 p^2,&j\geq3.
 \end{cases}
\]
Consequently,
\[
\begin{aligned}
 &H^{(A,p^{2e}B)}(D)
   +2\sum_{i=1}^{2e}(-1)^iH^{(A,p^{2e-i}B)}(D)\\
 &\quad=(\chi^2+\chi)H^{(A,B)}(D)
          +2pH^{(A,B)}(D/p^2)\\
 &\qquad\quad-2H^{(A,pB)}(D)+2H^{(A,B)}(D)\\
 &\qquad\quad+p^2\biggl(
       H^{(A,p^{2e-2}B)}(D/p^2)\\
 &\hspace{105pt}
       +2\sum_{i=1}^{2e-2}(-1)^i
          H^{(A,p^{2e-2-i}B)}(D/p^2)\biggr).
\end{aligned}
\]
Here the additional term $2pH^{(A,B)}(D/p^2)$
comes from the term with $i=2e-2$.

Apply \eqref{eq:one} to $H^{(A,pB)}(D)$ and the induction
hypothesis at $D/p^2$ to the expression in parentheses.
If $D/p^2$ is not an integer, all terms in those parentheses
vanish by convention. We obtain
\[
\begin{aligned}
 &(\chi^2-\chi)H^{(A,B)}(D)
       +p^2H^{(p^{2e-2}A,B)}(D/p^2)\\
 &\qquad=H^{(p^{2e}A,B)}(D),
\end{aligned}
\]
where we have used \eqref{eq:minus} together with
\[
 \frac{\varphi(p^{2e})}{\varphi(p^{2e-2})}=p^2
 \qquad(e\geq2).
\]
This proves \eqref{eq:switchHp}.

Finally, apply \eqref{eq:switchHp} successively to each
prime power $p^{2e}\parallel N_1$.
At each prime the coefficient is $1$ for $i=0$
and $2(-1)^i$ for $1\leq i\leq2e$.
Since $(N_1,N_2)=1$, the resulting coefficient of
$H^{(1,N/d)}(D)$ is
\[
 \prod_{\substack{p^i\parallel d\\i\geq1}}2(-1)^i
       =(-1)^{\Omega(d)}2^{\omega(d)}.
\]
This gives \eqref{eq:switchH}.
\end{proof}

For the class number in \eqref{eq:opening}, this gives
\[
\begin{aligned}
 H^{(16,9)}(D)
 ={}&H^{(1,144)}(D)-2H^{(1,72)}(D)
                      +2H^{(1,36)}(D)\\
    &-2H^{(1,18)}(D)+2H^{(1,9)}(D).
\end{aligned}
\]

\subsection{The level condition on binary quadratic forms}
In \eqref{eq:switchH} the levels $L=N/d$ need not be squares.
We shall use the following description of $H^{(1,L)}$.
A point $[x:y]$ of $\PP^1(\Z/L\Z)$ is a pair with $\gcd(x,y,L)=1$
modulo multiplication by a unit. For $L=1$ we count a single point.

\begin{lemma}\label{lem:classes}
Let $L\geq1$ and let $-D<0$ be a discriminant. For positive definite
integral forms of discriminant $-D$ we have
\begin{equation}\label{eq:lines}
\begin{aligned}
 H^{(1,L)}(D)
 &=\sum_{\substack{Q=[a,b,c]\bmod\Gamma_0(L)\\L\mid a}}
        \frac{2}{|\Aut(Q)\cap\Gamma_0(L)|}\\
 &=\sum_{Q\bmod\SL_2(\Z)}\frac{2}{|\Aut(Q)|}
    \#\{[x:y]\in\PP^1(\Z/L\Z):Q(x,y)\equiv0\pmod L\}.
\end{aligned}
\end{equation}
\end{lemma}

\begin{proof}
We first show that the two sums in \eqref{eq:lines} are equal.
Let $Q=[a,b,c]$ be a positive definite integral binary quadratic
form of discriminant $-D$. For
\[
 \gamma=
 \begin{pmatrix}
 x&x'\\
 y&y'
 \end{pmatrix}
 \in\SL_2(\Z),
\]
the leading coefficient of the transformed form
\[
 (Q\circ\gamma)(X,Y)=Q(xX+x'Y,yX+y'Y)
\]
is
\[
 ax^2+bxy+cy^2=Q(x,y).
\]
Hence the leading coefficient of $Q\circ\gamma$ is divisible
by $L$ if and only if
\[
                    Q(x,y)\equiv0\pmod L.
\]

Recall that the map
\[
 \begin{aligned}
 \SL_2(\Z)/\Gamma_0(L)&\longrightarrow\PP^1(\Z/L\Z),\\
 \begin{pmatrix}x&x'\\y&y'\end{pmatrix}\Gamma_0(L)
                         &\longmapsto[x:y]
 \end{aligned}
\]
is a bijection. Indeed, right multiplication by an element
of $\Gamma_0(L)$ multiplies the first column modulo $L$
by a unit. Conversely, two matrices whose first columns
represent the same point of $\PP^1(\Z/L\Z)$ belong to the
same coset. Surjectivity follows from the surjectivity of
the reduction map
$\SL_2(\Z)\longrightarrow\SL_2(\Z/L\Z)$.

For a fixed $\SL_2(\Z)$-class represented by $Q$, the group
$\Aut(Q)$ acts by left multiplication on the cosets
$\gamma\Gamma_0(L)$ satisfying the above congruence.
Two such cosets give $\Gamma_0(L)$-equivalent forms if
and only if they lie in the same $\Aut(Q)$-orbit.
The stabilizer of $\gamma\Gamma_0(L)$ in $\Aut(Q)$ is
\[
 \Aut(Q)\cap\gamma\Gamma_0(L)\gamma^{-1},
\]
which is conjugate to
\[
 \Aut(Q\circ\gamma)\cap\Gamma_0(L).
\]
By the orbit-stabilizer formula, the corresponding orbit
has cardinality
\[
 \frac{|\Aut(Q)|}
      {|\Aut(Q\circ\gamma)\cap\Gamma_0(L)|}.
\]
Multiplying this cardinality by $2/|\Aut(Q)|$ gives precisely
the weight of the $\Gamma_0(L)$-class of $Q\circ\gamma$
in the first sum of \eqref{eq:lines}. Summing over the
orbits and then over the $\SL_2(\Z)$-classes proves the
equality of the two sums.

We next show that their common value is $H^{(1,L)}(D)$
by verifying the recursions \eqref{eq:one} and
\eqref{eq:plus}. For $L=1$, the divisibility condition
on the leading coefficient is automatic and
$\Gamma_0(1)=\SL_2(\Z)$. The first sum therefore reduces
to the ordinary Hurwitz class number $H(D)$.

Let $p\nmid L$ be a prime, put $\chi=\bigl(\frac{-D}{p}\bigr)$
and let $j\geq1$.
We proceed by induction on the level, assuming that
\eqref{eq:lines} holds at all levels smaller than $p^jL$
and for all negative discriminants.
By the Chinese remainder theorem,
\[
 \PP^1(\Z/p^jL\Z)
 \cong\PP^1(\Z/L\Z)\times\PP^1(\Z/p^j\Z).
\]
Thus, for each form $Q$, the number of its zeros modulo
$p^jL$ is the product of the numbers of its zeros modulo
$L$ and modulo $p^j$.

\smallskip
\noindent
\emph{The case $j=1$.}
Suppose first that $Q$ is primitive at $p$, that is,
$p\nmid\gcd(a,b,c)$. For odd $p$, the number of zeros
of $Q$ in $\PP^1(\mathbb F_p)$ is determined by its
discriminant $b^2-4ac=-D$. More precisely, there are
two distinct zeros if $-D$ is a nonzero square modulo $p$,
one zero if $p\mid D$, and no zeros otherwise.
Hence the number of zeros is $1+\chi$.

The same formula holds for $p=2$, with $\chi$ interpreted
as the Kronecker symbol. Indeed, the three points of
$\PP^1(\mathbb F_2)$ are
\[
                 [1:0],\quad[0:1],\quad[1:1].
\]
If $b$ is even, the primitivity of $Q$ at $2$ gives
exactly one zero. If $b$ is odd, there are two zeros
when $ac$ is even and no zeros when $ac$ is odd.
These cases correspond respectively to
$-D\equiv1\pmod8$ and $-D\equiv5\pmod8$.

Suppose now that $Q$ is imprimitive at $p$.
Writing $Q=pQ_0$, we have
\[
             \operatorname{disc}(Q_0)=-D/p^2.
\]
In this case every point of $\PP^1(\mathbb F_p)$
is a zero of $Q$, so there are $p+1$ zeros.
Since $p\mid D$, we have $\chi=0$, and the number
of zeros exceeds $1+\chi$ by $p$.

Moreover, multiplication by $p$ gives a bijection
between the $\SL_2(\Z)$-classes of forms of discriminant
$-D/p^2$ and the classes of forms of discriminant $-D$
which are imprimitive at $p$. We have
$\Aut(Q)=\Aut(Q_0)$, and, since $p\nmid L$,
\[
 Q(x,y)\equiv0\pmod L
 \quad\Longleftrightarrow\quad
 Q_0(x,y)\equiv0\pmod L.
\]
Consequently, the contribution of the additional $p$
zeros is $pH^{(1,L)}(D/p^2)$ by the induction hypothesis.
The second sum in \eqref{eq:lines} at level $pL$ is
therefore
\[
 (1+\chi)H^{(1,L)}(D)
       +pH^{(1,L)}(D/p^2),
\]
which is $H^{(1,pL)}(D)$ by \eqref{eq:one}.

\smallskip
\noindent
\emph{The case $j\geq2$ and $p\nmid D$.}
In this case $Q$ is primitive at $p$ and its discriminant
is nonzero modulo $p$. Every projective zero modulo $p$
is therefore simple. By Hensel's lemma, each such zero
lifts uniquely to a zero in $\PP^1(\Z/p^j\Z)$.
It follows that the number of zeros modulo $p^j$ is
\[
                    1+\chi=\chi^2+\chi.
\]
Since $D/p^2$ is not an integer, the induction hypothesis
and \eqref{eq:plus} give
\[
 (\chi^2+\chi)H^{(1,L)}(D)
                   =H^{(1,p^jL)}(D).
\]

\smallskip
\noindent
\emph{The case $j\geq2$ and $p\mid D$.}
We use the first sum in \eqref{eq:lines}.
Let $Q=[a,b,c]$ be a form of discriminant $-D$
with $p^jL\mid a$. Since
\[
                    b^2-4ac=-D,
\]
we have $p\mid b$. Moreover, $p^2\mid a$ since $j\geq2$.
It follows that
\[
                   [a/p^2,b/p,c]
\]
is an integral binary quadratic form of discriminant
\[
             (b/p)^2-4(a/p^2)c=-D/p^2,
\]
whose leading coefficient is divisible by $p^{j-2}L$.
Conversely, the map
\[
                   [a,b,c]\longmapsto[p^2a,pb,c]
\]
recovers a form of discriminant $-D$ whose leading
coefficient is divisible by $p^jL$. Thus
\[
          [a,b,c]\longmapsto[a/p^2,b/p,c]
\]
is a bijection between the two sets of forms.
If $-D/p^2$ is not a discriminant, both sets are empty
and the assertion follows from \eqref{eq:plus}.

It remains to determine how this bijection affects
the equivalence classes and their weights.
Since
\[
 Q\circ\diag(p,1)^{-1}(X,Y)
       =Q(X/p,Y)
       =\frac{a}{p^2}X^2+\frac{b}{p}XY+cY^2,
\]
the action of $\Gamma_0(p^jL)$ on the original forms
corresponds to the action of
\[
 \diag(p,1)\Gamma_0(p^jL)\diag(p,1)^{-1}
\]
on the transformed forms. Indeed, for
$\gamma\in\Gamma_0(p^jL)$, we have
\[
 (Q\circ\gamma)\circ\diag(p,1)^{-1}
 =
 (Q\circ\diag(p,1)^{-1})
 \circ\bigl(\diag(p,1)\gamma\diag(p,1)^{-1}\bigr).
\]
In particular, the corresponding stabilizers have
the same order.

A direct computation gives
\[
 \diag(p,1)
 \begin{pmatrix}a&b\\c&d\end{pmatrix}
 \diag(p,1)^{-1}
 =
 \begin{pmatrix}a&pb\\c/p&d\end{pmatrix}.
\]
Consequently,
\[
\begin{aligned}
 &\diag(p,1)\Gamma_0(p^jL)\diag(p,1)^{-1}\\
 &\qquad=
 \left\{
 \begin{pmatrix}a&b\\c&d\end{pmatrix}
 \in\SL_2(\Z):
 p\mid b,\quad p^{j-1}L\mid c
 \right\}.
\end{aligned}
\]
This is a subgroup of $\Gamma_0(p^{j-1}L)$ of index $p$.
Indeed, for every
$\left(\begin{smallmatrix}a&b\\c&d\end{smallmatrix}\right)
\in\Gamma_0(p^{j-1}L)$, we have $p\nmid a$, and there
is a unique $t\bmod p$ such that $p\mid at+b$.
Right multiplication by
$\left(\begin{smallmatrix}1&t\\0&1\end{smallmatrix}\right)$
then gives an element of the above subgroup.

Using the index formula
\[
             [\SL_2(\Z):\Gamma_0(L)]=\psi(L),
\]
we obtain
\[
\begin{aligned}
 &[\Gamma_0(p^{j-2}L):
   \diag(p,1)\Gamma_0(p^jL)\diag(p,1)^{-1}]\\
 &\qquad=p[\Gamma_0(p^{j-2}L):\Gamma_0(p^{j-1}L)]\\
 &\qquad=p\frac{\psi(p^{j-1}L)}{\psi(p^{j-2}L)}\\
 &\qquad=\frac{\psi(p^j)}{\psi(p^{j-2})}.
\end{aligned}
\]

By the same orbit-stabilizer argument as at the beginning
of the proof, passing from $\Gamma_0(p^{j-2}L)$ to this
subgroup multiplies the weighted number of classes by
the index of the subgroup. Hence the first sum in
\eqref{eq:lines} at level $p^jL$ is
\[
 \frac{\psi(p^j)}{\psi(p^{j-2})}
       H^{(1,p^{j-2}L)}(D/p^2).
\]
Since $\chi=0$, this is precisely
$H^{(1,p^jL)}(D)$ by \eqref{eq:plus}.

The induction is complete.
\end{proof}

\section{The trace formula and the cusp sum}\label{sec:trace}

\subsection{The Eichler--Selberg trace formula}

We now apply the description of $H^{(1,L)}$ obtained in
Lemma~\ref{lem:classes} to the Eichler--Selberg trace formula.
Throughout this subsection, $L$ is an arbitrary positive
integer. In particular, $L$ need not be a square.

\begin{proposition}\label{prop:trace}
Let $k,L\geq1$ with $(k,L)=1$. Then
\begin{equation}\label{eq:trace}
\begin{aligned}
 \Tr(T_k\mid S_2(L))
 ={}&\sigma_1(k)
       -\frac12\sum_{r^2\leq4k}H^{(1,L)}(4k-r^2)\\
    &-\frac12\sum_{c\mid L}
       \varphi\bigl(\gcd(c,L/c)\bigr)
       \sum_{\substack{ab=k\\
              \gcd(c,L/c)\mid a-b}}\min(a,b).
\end{aligned}
\end{equation}
\end{proposition}

\begin{proof}
We use Popa's trace formula on the cuspidal subspace
\cite[Theorems~2 and~3]{Popa}, with weight two, trivial
character, level $L$ and Hecke index $k$. We use the
conjugacy classes in Theorem~2 to identify the class numbers
in our normalization, and the explicit formula in Theorem~3
for the cusp sum and the term specific to weight two.

\smallskip
\noindent
\emph{The elliptic term.}
In weight two the polynomial factor $p_0$ is identically one.
By \cite[(2.4) and (2.7)]{Popa}, an elliptic class contributes
$-1/2$ times its level factor divided by the order of its
stabilizer modulo $\{\pm I\}$. Consider an elliptic integral
matrix $M$ of determinant $k$, taken modulo $\{\pm I\}$.
To each representative
we associate the binary quadratic form
\[
 Q(x,y)=\det(w,Mw),\qquad
 w=\begin{pmatrix}x\\y\end{pmatrix}.
\]
Writing $M=(m_{ij})$, we obtain
\[
 Q(x,y)=m_{21}x^2+(m_{22}-m_{11})xy-m_{12}y^2.
\]
Its discriminant is
\[
 (m_{22}-m_{11})^2+4m_{12}m_{21}
       =(\Tr M)^2-4k<0.
\]
Thus $Q$ is definite. Replacing $M$ by $-M$ changes the signs of
both $Q$ and $\Tr M$. We choose the unique representative for
which $Q$ is positive definite and put $r=\Tr M$. The integer $r$
may be positive, negative or zero.

Conversely, let $Q=[a,b,c]$ be a positive definite
integral binary quadratic form of discriminant
$r^2-4k$. Since
\[
                  b^2-4ac=r^2-4k,
\]
the integers $b$ and $r$ have the same parity. Hence
\[
 M=\begin{pmatrix}
       (r-b)/2&-c\\
       a&(r+b)/2
   \end{pmatrix}
\]
is an integral matrix satisfying
\[
 \Tr M=r,\qquad
 \det M=\frac{r^2-b^2}{4}+ac=k,
\]
and
\[
                       \det(w,Mw)=Q(x,y).
\]
These constructions are inverse to one another for
fixed $r$ and positive definite $Q$.

We next describe the effect of conjugation on this
correspondence. For every $\gamma\in\SL_2(\Z)$, we have
\[
\begin{aligned}
 \det(w,\gamma^{-1}M\gamma w)
 &=\det(\gamma w,M\gamma w)\\
 &=Q(\gamma w),
\end{aligned}
\]
since $\det\gamma=1$. Thus conjugation of $M$ by
$\gamma$ corresponds to the usual action of $\gamma$
on binary quadratic forms. In particular,
\[
 \gamma^{-1}M\gamma=M
 \quad\Longleftrightarrow\quad
 Q\circ\gamma=Q.
\]
It follows that the centralizer of $M$ in $\SL_2(\Z)$
is precisely $\Aut(Q)$. The reciprocal of the order
of its stabilizer modulo $\{\pm I\}$ is therefore
\[
 \frac{1}{|\Aut(Q)/\{\pm I\}|}
                  =\frac{2}{|\Aut(Q)|}.
\]

To compute the level factor we use \cite[(2.3) and (2.17)]{Popa}.
Writing $\gamma$ for the inverse of Popa's representative
identifies $\Gamma_0(L)\backslash\SL_2(\Z)$ with
$\SL_2(\Z)/\Gamma_0(L)$.
For the trivial character the level factor is the number of cosets
\[
 \gamma\Gamma_0(L)\in\SL_2(\Z)/\Gamma_0(L)
\]
for which the lower left entry of $\gamma^{-1}M\gamma$
is divisible by $L$. Since $(k,L)=1$, the diagonal
entries of every such matrix are units modulo $L$,
and the trivial character contributes a factor of one.

Write
\[
 \gamma=\begin{pmatrix}x&x'\\y&y'\end{pmatrix}
 \in\SL_2(\Z).
\]
As
\[
 \gamma^{-1}=\begin{pmatrix}y'&-x'\\-y&x\end{pmatrix},
\]
the lower left entry of $\gamma^{-1}M\gamma$ is
\[
\begin{aligned}
 \begin{pmatrix}-y&x\end{pmatrix}
 M\begin{pmatrix}x\\y\end{pmatrix}
 &=\begin{pmatrix}-y&x\end{pmatrix}
   \begin{pmatrix}
       (r-b)/2&-c\\
       a&(r+b)/2
   \end{pmatrix}
   \begin{pmatrix}x\\y\end{pmatrix}\\
 &=ax^2+bxy+cy^2\\
 &=Q(x,y).
\end{aligned}
\]
Consequently, the level condition is equivalent to
\[
                       Q(x,y)\equiv0\pmod L.
\]
Under the identification
\[
 \SL_2(\Z)/\Gamma_0(L)\cong\PP^1(\Z/L\Z)
\]
used in Lemma~\ref{lem:classes}, the level factor is
therefore
\[
 \#\{[x:y]\in\PP^1(\Z/L\Z):
                         Q(x,y)\equiv0\pmod L\}.
\]

Thus, for each integer $r$ with $r^2<4k$, the elliptic
contribution is
\[
 -\frac12
 \sum_{\substack{Q\bmod\SL_2(\Z)\\
            \operatorname{disc}(Q)=r^2-4k}}
 \frac{2}{|\Aut(Q)|}
 \#\{[x:y]\in\PP^1(\Z/L\Z): Q(x,y)\equiv0\pmod L\},
\]
where $Q$ runs over positive definite integral forms, including
imprimitive forms. By \eqref{eq:lines}, this equals
$-\tfrac12 H^{(1,L)}(4k-r^2)$.
Summing over all integers $r$ with $r^2<4k$ gives the elliptic term
\[
             -\frac12\sum_{r^2<4k}
                       H^{(1,L)}(4k-r^2).
\]

\smallskip
\noindent
\emph{The scalar term.}
By \cite[Remark~3.8]{Popa}, only scalar matrices contribute
at discriminant zero. If $k$ is a square, there is one such
class modulo sign. Its class invariant is $1/6$ and every coset
contributes to its level factor, giving
$\tfrac12\cdot\tfrac16\psi(L)=\psi(L)/12$ in total.
Since $H^{(1,L)}(0)=-\psi(L)/12$, we can include this term
in the class-number sum. Indeed,
\[
 -\frac12\sum_{r^2=4k}H^{(1,L)}(4k-r^2)
 =
 \begin{cases}
  -H^{(1,L)}(0)=\psi(L)/12,& k\text{ is a square},\\
  0,&\text{otherwise}.
 \end{cases}
\]
Hence the elliptic and scalar terms together give
\[
             -\frac12\sum_{r^2\leq4k}
                       H^{(1,L)}(4k-r^2).
\]

\smallskip
\noindent
\emph{The cusp sum.}
Recall that the cusps of $\Gamma_0(L)$ may be represented
by fractions with denominators $c\mid L$. For a fixed
denominator $c$, the inequivalent cusps are parametrized
by the reduced residue classes modulo $\gcd(c,L/c)$.
In particular, their number is
\[
                   \varphi\bigl(\gcd(c,L/c)\bigr).
\]

Let $a,b$ be positive integers with $ab=k$.
In \cite[Theorem~3 and Lemma~4.2]{Popa}, take the trivial
character, whose conductor is one, and the factorization
$L=c(L/c)$. The contribution associated with $c$ requires
a solution to
\[
 \begin{cases}
 x\equiv a\pmod c,\\
 x\equiv b\pmod{L/c}.
 \end{cases}
\]
By the Chinese remainder theorem, this system is soluble
if and only if
\[
                         \gcd(c,L/c)\mid a-b.
\]
Moreover, since $(k,L)=1$, both $a$ and $b$ are prime
to $L$, and every solution is a unit modulo $L$.
The character factor is therefore equal to one.

In weight two, the factor attached to the factorization
$ab=k$ is $\min(a,b)$. It follows that the cusp term is
\[
 -\frac12\sum_{ab=k}\min(a,b)
       \sum_{\substack{c\mid L\\
              \gcd(c,L/c)\mid a-b}}
       \varphi\bigl(\gcd(c,L/c)\bigr).
\]
Here the sum runs over ordered positive factorizations
of $k$. The factor $1/2$ accounts for the two orders
when $a\neq b$, while the diagonal term $a=b$ receives
half weight.

Interchanging the two finite sums gives
\[
 -\frac12\sum_{c\mid L}\varphi\bigl(\gcd(c,L/c)\bigr)
       \sum_{\substack{ab=k\\
              \gcd(c,L/c)\mid a-b}}\min(a,b).
\]

\smallskip
\noindent
\emph{The weight-two term.}
The last term in \cite[Theorem~3]{Popa} for weight two
and trivial character is
\[
 \sum_{\substack{d\mid k\\(d,L)=1}}\frac{k}{d}
 =\sum_{d\mid k}\frac{k}{d}=\sigma_1(k),
\]
since $(k,L)=1$.
Combining the four contributions proves \eqref{eq:trace}.
\end{proof}

For $L=1$, we have $S_2(1)=0$ and $H^{(1,1)}=H$.
Thus \eqref{eq:trace} reduces to
\[
 \sum_{r^2\leq4k}H(4k-r^2)
 =2\sigma_1(k)-\sum_{ab=k}\min(a,b),
\]
which is the classical Kronecker--Hurwitz class number
relation recalled in the introduction.

\subsection{The trace attached to a pair}

We now return to the coprime factorization $N=N_1N_2$
in \eqref{eq:level}, where $N_1=u^2$ and $N_2=v^2$.
In view of \eqref{eq:switchH}, the modified class numbers
$\HN$ can be obtained by taking a suitable linear
combination of the class numbers $H^{(1,N/d)}$ for
$d\mid N_1$. We apply the same linear combination to
the trace formulas at the levels $N/d$ and evaluate
the resulting cusp sum.

\begin{proposition}\label{prop:signedtrace}
For every pair satisfying \eqref{eq:level} and every
positive integer $k$ with $(k,N)=1$, we have
\begin{equation}\label{eq:signedtrace}
 b(k)=2\sum_{d\mid N_1}(-1)^{\Omega(d)}2^{\omega(d)}
                   \Tr(T_k\mid S_2(N/d)),
\end{equation}
where $b(k)$ is given by \eqref{eq:b}.
\end{proposition}

\begin{proof}
Since $(k,N)=1$, we have $(k,N/d)=1$ for every
$d\mid N_1$. We may therefore apply Proposition~\ref{prop:trace}
at each of the levels $N/d$. Substituting \eqref{eq:trace}
into the right-hand side of \eqref{eq:signedtrace},
we evaluate the three resulting sums separately.

\smallskip
\noindent
\emph{The divisor sum.}
Since $N_1$ is a square and the function
$(-1)^{\Omega(d)}2^{\omega(d)}$ is multiplicative,
we have
\[
\begin{aligned}
 \sum_{d\mid N_1}(-1)^{\Omega(d)}2^{\omega(d)}
 &=\prod_{p^{2e}\parallel N_1}
       \left(1+2\sum_{i=1}^{2e}(-1)^i\right)\\
 &=1.
\end{aligned}
\]
Indeed, at each prime $p\mid N_1$, the terms with
positive exponents cancel in pairs. Hence the
contribution of the divisor sums is
\[
 2\sigma_1(k)
 \sum_{d\mid N_1}(-1)^{\Omega(d)}2^{\omega(d)}
 =2\sigma_1(k).
\]

\smallskip
\noindent
\emph{The class-number sum.}
Interchanging the two finite sums and applying
\eqref{eq:switchH}, we obtain
\[
\begin{aligned}
 &\sum_{d\mid N_1}(-1)^{\Omega(d)}2^{\omega(d)}
       \sum_{r^2\leq4k}H^{(1,N/d)}(4k-r^2)\\
 &\qquad=
 \sum_{r^2\leq4k}
       \sum_{d\mid N_1}(-1)^{\Omega(d)}2^{\omega(d)}
                      H^{(1,N/d)}(4k-r^2)\\
 &\qquad=
 \sum_{r^2\leq4k}\HN(4k-r^2).
\end{aligned}
\]
Since \eqref{eq:switchH} also holds for $D=0$,
this identity includes the contributions of the
two endpoints when $k$ is a square.

\smallskip
\noindent
\emph{The cusp sum.}
Fix an ordered factorization $ab=k$ with $a,b>0$.
After interchanging the summation over $d$ with
the summation over the factorizations of $k$,
it suffices to prove that
\begin{equation}\label{eq:cuspreduction}
\begin{aligned}
 &\sum_{d\mid N_1}(-1)^{\Omega(d)}2^{\omega(d)}
   \sum_{\substack{c\mid N/d\\
          \gcd(c,N/(dc))\mid a-b}}
       \varphi\bigl(\gcd(c,N/(dc))\bigr)\\
 &\qquad=
   \sum_{\substack{c\mid N_2\\
          u\gcd(c,N_2/c)\mid a-b}}
       \varphi\bigl(u\gcd(c,N_2/c)\bigr).
\end{aligned}
\end{equation}

We first observe that the sum on the left-hand side
of \eqref{eq:cuspreduction} factors over the primes
dividing $N$. Indeed, for $c\mid N/d$, we have
\[
 \gcd(c,N/(dc))
 =
 \prod_{p\mid N}
 p^{\min\{v_p(c),\,v_p(N)-v_p(d)-v_p(c)\}}.
\]
By the multiplicativity of $\varphi$, the corresponding
weight is the product of its local contributions.
Moreover, the condition $\gcd(c,N/(dc))\mid a-b$
is equivalent to the corresponding divisibility
condition at each prime dividing $N$.
We may therefore evaluate the contribution of each
prime separately.

Fix a prime $p$ with $p^{2e}\parallel N_1$.
Since $(N_1,N_2)=1$, we have $p\nmid N_2$.
Put $i=v_p(d)$, so that $0\leq i\leq2e$ and
the $p$-part of the level $N/d$ is $p^{2e-i}$.
The local factor of the coefficient
$(-1)^{\Omega(d)}2^{\omega(d)}$ is
\[
 \begin{cases}
 1,&i=0,\\
 2(-1)^i,&1\leq i\leq2e.
 \end{cases}
\]

For a cusp denominator $c\mid N/d$, write $j=v_p(c)$.
Then $0\leq j\leq2e-i$ and
\[
 v_p\bigl(\gcd(c,N/(dc))\bigr)
             =\min(j,2e-i-j).
\]
Thus the local contribution of this denominator is
$\varphi(p^r)$, where
\[
                   r=\min(j,2e-i-j),
\]
subject to the condition $p^r\mid a-b$.

We now collect the terms with the same exponent $r$.
Since $0\leq r\leq e$, we distinguish two cases.

\smallskip
\noindent
\emph{Case 1. $0\leq r<e$.}
For fixed $i$, the equation
\[
                   \min(j,2e-i-j)=r
\]
has at most two solutions,
\[
                   j=r,\qquad j=2e-i-r.
\]
These solutions are distinct when $2e-i>2r$ and
coincide when $2e-i=2r$. If $2e-i<2r$, there are
no solutions. Consequently,
\[
\begin{aligned}
 &\#\{0\leq j\leq2e-i:
                \min(j,2e-i-j)=r\}\\
 &\qquad=
 \begin{cases}
 2,&0\leq i<2e-2r,\\
 1,&i=2e-2r,\\
 0,&i>2e-2r.
 \end{cases}
\end{aligned}
\]

All these terms carry the same factor $\varphi(p^r)$
and are subject to the same condition $p^r\mid a-b$.
Their total coefficient in the weighted sum over $i$
is therefore
\[
\begin{aligned}
 &2+2\sum_{i=1}^{2e-2r-1}2(-1)^i
                   +2(-1)^{2e-2r}\\
 &\qquad=2+4\sum_{i=1}^{2e-2r-1}(-1)^i+2\\
 &\qquad=2-4+2\\
 &\qquad=0,
\end{aligned}
\]
since $2e-2r-1$ is odd. Hence all contributions
corresponding to $0\leq r<e$ cancel.

\smallskip
\noindent
\emph{Case 2. $r=e$.}
In this case the equality
\[
                   \min(j,2e-i-j)=e
\]
requires
\[
                   j\geq e,\qquad 2e-i-j\geq e.
\]
Adding these inequalities gives $2e-i\geq2e$.
Since $i\geq0$, we must have $i=0$, and consequently
$j=e$. This is the unique possibility, and its
coefficient is one.

It follows that the entire local contribution at
$p^{2e}\parallel N_1$ reduces to
\[
                     \varphi(p^e),
\]
subject to the divisibility condition
\[
                         p^e\mid a-b.
\]

\smallskip
We now combine the local contributions.
Since
\[
              N_1=u^2,\qquad
              u=\prod_{p^{2e}\parallel N_1}p^e,
\]
the primes dividing $N_1$ contribute the factor
\[
 \prod_{p^{2e}\parallel N_1}\varphi(p^e)=\varphi(u)
\]
together with the condition $u\mid a-b$.

At the primes dividing $N_2$, the level is unaffected
by the summation over $d\mid N_1$. Thus the contribution
of these primes is
\[
 \sum_{\substack{c\mid N_2\\
             \gcd(c,N_2/c)\mid a-b}}
             \varphi\bigl(\gcd(c,N_2/c)\bigr).
\]
Since $(u,N_2)=1$, we have
\[
 \varphi(u)\varphi\bigl(\gcd(c,N_2/c)\bigr)
       =\varphi\bigl(u\gcd(c,N_2/c)\bigr),
\]
and the two conditions
\[
             u\mid a-b,\qquad
             \gcd(c,N_2/c)\mid a-b
\]
are equivalent to
\[
                   u\gcd(c,N_2/c)\mid a-b.
\]
This proves \eqref{eq:cuspreduction}.

Multiplying \eqref{eq:cuspreduction} by $\min(a,b)$
and summing over all ordered positive factorizations
$ab=k$, we conclude that the weighted cusp sum is
\[
 \sum_{c\mid N_2}\varphi\bigl(u\gcd(c,N_2/c)\bigr)
       \sum_{\substack{ab=k\\
         u\gcd(c,N_2/c)\mid a-b}}\min(a,b).
\]

Combining the three contributions, we obtain
\[
\begin{aligned}
 &2\sum_{d\mid N_1}(-1)^{\Omega(d)}2^{\omega(d)}
               \Tr(T_k\mid S_2(N/d))\\
 &\quad=2\sigma_1(k)
          -\sum_{r^2\leq4k}\HN(4k-r^2)\\
 &\qquad\quad
       -\sum_{c\mid N_2}
          \varphi\bigl(u\gcd(c,N_2/c)\bigr)
          \sum_{\substack{ab=k\\
             u\gcd(c,N_2/c)\mid a-b}}\min(a,b)\\
 &\quad=b(k),
\end{aligned}
\]
as required.
\end{proof}

\begin{remark}\label{rem:cuspdenominators}
The cancellation in the proof of
Proposition~\ref{prop:signedtrace} admits a simple
interpretation in terms of the cusp denominators at
level $N$. For every $p^{2e}\parallel N_1$, the only
surviving contribution comes from $i=0$ and $j=e$.
Consequently, the weighted cusp sum is precisely the
part of the cusp sum at level $N$ corresponding to
denominators of the form
\[
                         uc,\qquad c\mid N_2.
\]
Indeed, for such a denominator we have
\[
 \gcd\left(uc,\frac{N}{uc}\right)
 =\gcd\left(uc,\frac{uN_2}{c}\right)
 =u\gcd(c,N_2/c),
\]
which explains both the argument of Euler's totient
function and the divisibility condition in \eqref{eq:b}.

For example, consider the pair $(N_1,N_2)=(16,9)$.
The relevant levels are $144,72,36,18$ and $9$,
with coefficients $1,-2,2,-2$ and $2$, respectively.
We illustrate the cancellation at $p=2$.

For each level $144/d$, the last three columns of
the following table give the numbers of choices of
$j$ for which $\min(j,4-v_2(d)-j)=r$, before imposing
the condition $2^r\mid a-b$.
\[
\begin{array}{c|c|r|ccc}
 d & 144/d & (-1)^{\Omega(d)}2^{\omega(d)}
       & r=0 & r=1 & r=2\\
 \hline
 1  &144& 1 &2&2&1\\
 2  &72 &-2 &2&2&0\\
 4  &36 & 2 &2&1&0\\
 8  &18 &-2 &2&0&0\\
 16 &9  & 2 &1&0&0\\
 \hline
 \multicolumn{3}{c|}{\text{Weighted sum}}
             &0&0&1
\end{array}
\]
Thus the contributions corresponding to
$\varphi(1)$ and $\varphi(2)$ cancel, leaving only
$\varphi(4)$ together with the condition $4\mid a-b$.

Since $u=4$ and $N_2=9$, the surviving cusp
denominators at level $144$ are
\[
                         4,\quad12,\quad36.
\]
The corresponding greatest common divisors are
\[
 \gcd(4,36)=4,\qquad
 \gcd(12,12)=12,\qquad
 \gcd(36,4)=4.
\]
The two denominators $4$ and $36$ give the same modulus $4$,
whereas the denominator $12$ gives the modulus $12$. Thus the cusp
sum subtracted in \eqref{eq:b} is
\begin{equation}\label{eq:cusps144}
 2\varphi(4)\sum_{\substack{ab=k\\4\mid a-b}}\min(a,b)
 +\varphi(12)\sum_{\substack{ab=k\\12\mid a-b}}\min(a,b).
\end{equation}
This accounts for the two totient weights in \eqref{eq:opening}.
\end{remark}

\section{The projection onto the newspace}
\label{sec:projection}

We now turn to the proof of Theorem~\ref{thm:F}.
The identity \eqref{eq:signedtrace} expresses $b(k)$
as a linear combination of Hecke traces at the levels
$N/d$ for $d\mid N_1$, provided that $(k,N)=1$.
Since $b(k)=0$ whenever $(k,N)>1$, the series $\Fclass$
is obtained from the corresponding linear combination
of trace forms by restricting their Fourier expansions
to indices prime to $N$.

For square $N$, we show that this restriction preserves $S_2(N)$
and leaves the projection onto the newspace unchanged. It then
suffices to determine the new component of the trace form at
level $N$, since all lower levels contribute only oldforms.

\subsection{Restriction to indices prime to the level}

At level $L$ we use the normalization
\begin{equation}\label{eq:Hecke}
 [q^n]T_mh
 =\sum_{\substack{d\mid(m,n)\\(d,L)=1}}
       d\,[q^{mn/d^2}]h.
\end{equation}
For a prime $p$, define the operators $U_p$ and $V_p$ by
\[
 U_ph=\sum_{n\geq1}([q^{pn}]h)q^n,
 \qquad
 (V_ph)(\tau)=h(p\tau).
\]
In particular, $T_p=U_p$ whenever $p\mid L$.

The operator $V_pU_p$ retains precisely the Fourier
terms whose indices are divisible by $p$. The following
lemma describes the effect of removing these terms
on the newspace projection.

\begin{lemma}\label{lem:remove}
Let $N$ be a square and let $h\in S_2(N)$. Then
\[
 \sum_{\substack{n\geq1\\(n,N)=1}}([q^n]h)q^n
 =\prod_{p\mid N}(1-V_pU_p)h
 \equiv h\pmod{\Sold(N)}.
\]
In particular, the series on the left belongs to
$S_2(N)$ and has the same projection onto $\Snew(N)$
as $h$.
\end{lemma}

\begin{proof}
By the definitions of $U_p$ and $V_p$, we have
\[
\begin{aligned}
 V_pU_ph
 &=\sum_{n\geq1}([q^{pn}]h)q^{pn}\\
 &=\sum_{\substack{n\geq1\\p\mid n}}
                         ([q^n]h)q^n.
\end{aligned}
\]
Consequently,
\[
 (1-V_pU_p)h
 =\sum_{\substack{n\geq1\\p\nmid n}}
                         ([q^n]h)q^n.
\]
The operators $V_pU_p$ commute for distinct primes,
as is clear from their action on Fourier expansions.
Applying the above identity successively to all primes
dividing $N$ gives
\[
 \prod_{p\mid N}(1-V_pU_p)h
 =\sum_{\substack{n\geq1\\(n,N)=1}}
                         ([q^n]h)q^n.
\]

It remains to show that the difference between $h$ and
the restricted series lies in the oldspace.
Fix a prime $p\mid N$. Since $N$ is a square, we have
$p^2\mid N$. We first prove that
\begin{equation}\label{eq:Uplower}
                  U_pS_2(N)\subseteq S_2(N/p).
\end{equation}

For $j\bmod p$, put
\[
 \rho_j=\begin{pmatrix}1&j\\0&p\end{pmatrix}.
\]
Using the weight-two slash operator, we have
\[
\begin{aligned}
 \sum_{j\bmod p}h|_2\rho_j
 &=\frac1p\sum_{j\bmod p}
            h\left(\frac{\tau+j}{p}\right)\\
 &=\sum_{n\geq1}([q^n]h)q^{n/p}
       \left(\frac1p\sum_{j\bmod p}e^{2\pi i nj/p}\right)\\
 &=\sum_{n\geq1}([q^{pn}]h)q^n\\
 &=U_ph.
\end{aligned}
\]

Let
\[
 \gamma=\begin{pmatrix}a&b\\c&d\end{pmatrix}
                   \in\Gamma_0(N/p).
\]
Since $N/p\mid c$ and $p^2\mid N$, we have $p\mid c$.
It follows from $ad-bc=1$ that
\[
                       ad\equiv1\pmod p.
\]
In particular, $a+jc$ is invertible modulo $p$ for
every $j\bmod p$.

For each $j\bmod p$, choose $j'\bmod p$ such that
\[
             j'\equiv(b+jd)(a+jc)^{-1}\pmod p.
\]
A direct computation gives
\[
\begin{aligned}
 \rho_j\gamma\rho_{j'}^{-1}
 &=
 \begin{pmatrix}1&j\\0&p\end{pmatrix}
 \begin{pmatrix}a&b\\c&d\end{pmatrix}
 \begin{pmatrix}1&-j'/p\\0&1/p\end{pmatrix}\\
 &=
 \begin{pmatrix}
 a+jc & \dfrac{b+jd-(a+jc)j'}p\\
 pc   & d-cj'
 \end{pmatrix}.
\end{aligned}
\]
The upper right entry is an integer by the choice
of $j'$, and the lower left entry is divisible by $N$
since $N/p\mid c$. The determinant is one, so
\[
              \rho_j\gamma\rho_{j'}^{-1}
                         \in\Gamma_0(N).
\]

Moreover, since $p\mid c$, we have
\[
                 j'\equiv ba^{-1}+da^{-1}j\pmod p.
\]
As $da^{-1}$ is a unit modulo $p$, the map
$j\mapsto j'$ permutes the residue classes modulo $p$.
Using the invariance of $h$ under $\Gamma_0(N)$,
we therefore obtain
\[
\begin{aligned}
 (U_ph)|_2\gamma
 &=\sum_{j\bmod p}h|_2\rho_j\gamma\\
 &=\sum_{j\bmod p}
     \bigl(h|_2(\rho_j\gamma\rho_{j'}^{-1})\bigr)
          |_2\rho_{j'}\\
 &=\sum_{j\bmod p}h|_2\rho_{j'}\\
 &=\sum_{j'\bmod p}h|_2\rho_{j'}\\
 &=U_ph.
\end{aligned}
\]
Thus $U_ph$ is invariant under $\Gamma_0(N/p)$.

Since each $\rho_j$ belongs to
$\mathrm{GL}_2^+(\Q)$ and maps rational cusps to
rational cusps, the cuspidality of $h$ implies that
each summand $h|_2\rho_j$ vanishes at every cusp.
Consequently, $U_ph$ is a cusp form of level $N/p$,
which proves \eqref{eq:Uplower}.

By the definition of the oldspace, we now have
\[
 V_pU_ph\in V_pS_2(N/p)\subseteq\Sold(N).
\]
In particular,
\[
 (1-V_pU_p)h\in S_2(N)
 \qquad\text{and}\qquad
 (1-V_pU_p)h\equiv h\pmod{\Sold(N)}.
\]
Applying this congruence successively to all primes
dividing $N$ completes the proof.
\end{proof}

\subsection{Trace forms and the proof of Theorem~\ref{thm:F}}
\label{sec:proofF}

We first recall the relation between Hecke traces
and Fourier coefficients arising from the duality
between the Hecke algebra and the space of cusp forms.

\begin{lemma}\label{lem:traceform}
Let $L\geq1$ and let $V$ be a subspace of $S_2(L)$
stable under all Hecke operators. Then the trace form
\[
             \sum_{k\geq1}\Tr(T_k\mid V)q^k
\]
belongs to $V$.
\end{lemma}

\begin{proof}
Consider the bilinear pairing
\begin{equation}\label{eq:pairing}
\begin{aligned}
 \operatorname{span}_{\C}\{T_k|_V:k\geq1\}\times V
 &\longrightarrow\C,\\
 (T,h)&\longmapsto[q]Th.
\end{aligned}
\end{equation}
We show that this pairing is perfect.

Taking $n=1$ in \eqref{eq:Hecke}, we obtain
\begin{equation}\label{eq:firstHecke}
                   [q]T_kh=[q^k]h
\end{equation}
for every $k\geq1$ and every $h\in V$.

Suppose first that $h\in V$ satisfies
\[
                         [q]Th=0
\]
for every $T$ in the first factor of
\eqref{eq:pairing}. In particular,
\[
                 [q^k]h=[q]T_kh=0
                 \qquad(k\geq1).
\]
All the Fourier coefficients of $h$ vanish, so $h=0$.
Thus the pairing is nondegenerate in the second variable.

Conversely, suppose that $T$ satisfies
\[
                    [q]Th=0
                    \qquad\text{for every }h\in V.
\]
For any $k\geq1$, the commutativity of the Hecke
operators and \eqref{eq:firstHecke} give
\[
\begin{aligned}
 [q^k]Th
 &=[q]T_kTh\\
 &=[q]TT_kh\\
 &=0,
\end{aligned}
\]
where the last equality follows from $T_kh\in V$.
It follows that $Th=0$ for every $h\in V$, and hence
$T=0$ as an endomorphism of $V$. Thus the pairing is
also nondegenerate in the first variable.

Since both spaces are finite-dimensional, the pairing
\eqref{eq:pairing} is perfect. In particular, it induces
an isomorphism
\[
 V\longrightarrow
 \left(\operatorname{span}_{\C}
              \{T_k|_V:k\geq1\}\right)^\vee,
 \qquad
 h\longmapsto\bigl(T\longmapsto[q]Th\bigr).
\]

Now consider the trace functional
\[
                       T\longmapsto\Tr(T\mid V).
\]
By the above isomorphism, there exists a unique
$h\in V$ such that
\[
                       [q]Th=\Tr(T\mid V)
\]
for every $T$ in the first factor of
\eqref{eq:pairing}. Taking $T=T_k$ and using
\eqref{eq:firstHecke}, we obtain
\[
              [q^k]h=[q]T_kh=\Tr(T_k\mid V).
\]
Consequently,
\[
                h=\sum_{k\geq1}\Tr(T_k\mid V)q^k,
\]
which proves the assertion.
\end{proof}

\begin{proof}[Proof of Theorem~\ref{thm:F}]
We first determine the projection of the trace form
of $S_2(N)$ onto the newspace.

By the theory of newforms \cite{AL,Li}, we have the
orthogonal decomposition
\begin{equation}\label{eq:oldnew}
                S_2(N)=\Sold(N)\oplus\Snew(N).
\end{equation}
Recall that $\Snew(N)$ has a basis consisting of the
normalized newforms of primitive level $N$, with distinct
Galois conjugates counted separately. For each
$f\in\SN{N}$, we have
\[
                        T_kf=a_k(f)f
                        \qquad(k\geq1).
\]
It follows that
\[
          \Tr(T_k\mid\Snew(N))
              =\sum_{f\in\SN{N}}a_k(f).
\]
Hence the trace form of the newspace is
\begin{equation}\label{eq:newtrace}
\begin{aligned}
 \sum_{k\geq1}\Tr(T_k\mid\Snew(N))q^k
 &=\sum_{k\geq1}\sum_{f\in\SN{N}}a_k(f)q^k\\
 &=\sum_{f\in\SN{N}}f\\
 &=g.
\end{aligned}
\end{equation}

We next consider the oldspace. For $M\mid N$, $d\mid N/M$
and $h\in S_2(M)$, write $V_dh(\tau)=h(d\tau)$. If $p\nmid N$,
then $p\nmid d$, so \eqref{eq:Hecke} gives
$T_p(V_dh)=V_d(T_ph)$. Thus $T_p$ preserves $\Sold(N)$.
For primes $p\mid N$, we have $T_p=U_p$, and
\eqref{eq:Uplower} gives
\[
\begin{aligned}
 T_p\Sold(N)
 &\subseteq U_pS_2(N)\\
 &\subseteq S_2(N/p)\\
 &\subseteq\Sold(N).
\end{aligned}
\]
Here $S_2(N/p)$ is viewed as a subspace of $S_2(N)$
under the natural inclusion.

The Hecke relations now imply that $\Sold(N)$ is
stable under all Hecke operators. Applying
Lemma~\ref{lem:traceform} to $\Sold(N)$, we obtain
\begin{equation}\label{eq:oldtrace}
          \sum_{k\geq1}\Tr(T_k\mid\Sold(N))q^k
                       \in\Sold(N).
\end{equation}

By the decomposition \eqref{eq:oldnew} and the
additivity of traces, we have
\[
 \Tr(T_k\mid S_2(N))
 =
 \Tr(T_k\mid\Snew(N))
 +\Tr(T_k\mid\Sold(N)).
\]
Combining this identity with \eqref{eq:newtrace}
and \eqref{eq:oldtrace} yields
\begin{equation}\label{eq:traceprojection}
 \sum_{k\geq1}\Tr(T_k\mid S_2(N))q^k
                  \equiv g\pmod{\Sold(N)}.
\end{equation}

We now return to the form $\Fclass$.
By Proposition~\ref{prop:signedtrace} and the convention
that $b(k)=0$ whenever $(k,N)>1$, we have
\[
\begin{aligned}
 F
 &=\sum_{\substack{k\geq1\\(k,N)=1}}b(k)q^k\\
 &=2\sum_{\substack{k\geq1\\(k,N)=1}}
     \sum_{d\mid N_1}(-1)^{\Omega(d)}2^{\omega(d)}
             \Tr(T_k\mid S_2(N/d))q^k\\
 &=2\sum_{d\mid N_1}(-1)^{\Omega(d)}2^{\omega(d)}
     \sum_{\substack{k\geq1\\(k,N)=1}}
             \Tr(T_k\mid S_2(N/d))q^k.
\end{aligned}
\]

For every $d\mid N_1$, Lemma~\ref{lem:traceform}
applied at level $N/d$ gives
\[
 \sum_{k\geq1}\Tr(T_k\mid S_2(N/d))q^k
                 \in S_2(N/d)\subseteq S_2(N).
\]
We may therefore apply Lemma~\ref{lem:remove} to
the linear combination of these trace forms and obtain
\begin{equation}\label{eq:traceform}
\begin{aligned}
 F={}&2\prod_{p\mid N}(1-V_pU_p)\\
 &\quad\cdot\left(
 \sum_{d\mid N_1}(-1)^{\Omega(d)}2^{\omega(d)}
 \sum_{k\geq1}\Tr(T_k\mid S_2(N/d))q^k
 \right).
\end{aligned}
\end{equation}
In particular, $F\in S_2(N)$.

It remains to determine its projection onto the
newspace. By Lemma~\ref{lem:remove}, the operator
\[
                    \prod_{p\mid N}(1-V_pU_p)
\]
acts as the identity modulo $\Sold(N)$. Consequently,
\[
\begin{aligned}
 F\equiv{}&
 2\sum_{d\mid N_1}(-1)^{\Omega(d)}2^{\omega(d)}\\
 &\quad\cdot\sum_{k\geq1}
       \Tr(T_k\mid S_2(N/d))q^k
       \pmod{\Sold(N)}.
\end{aligned}
\]

For every divisor $d>1$ of $N_1$, the level $N/d$
is a proper divisor of $N$. Hence
\[
 \sum_{k\geq1}\Tr(T_k\mid S_2(N/d))q^k
             \in S_2(N/d)\subseteq\Sold(N).
\]
Thus only the term corresponding to $d=1$ contributes
to the newspace. Since its coefficient in the sum
over $d$ is one, we obtain from
\eqref{eq:traceprojection} that
\[
\begin{aligned}
 F
 &\equiv2\sum_{k\geq1}\Tr(T_k\mid S_2(N))q^k\\
 &\equiv2g\\
 &\equiv2\sum_{f\in\SN{N}}f
                  \pmod{\Sold(N)}.
\end{aligned}
\]
It follows that
\[
             \Fclass=2\sum_{f\in\SN{N}}f+\Fold,
             \qquad \Fold\in\Sold(N),
\]
which completes the proof.
\end{proof}

\subsection{Nonvanishing of the constructed cusp forms}

Theorem~\ref{thm:F} shows that the projection of
$\Fclass$ onto the newspace is independent of the
choice of the coprime factorization $N=N_1N_2$.
In particular, whenever $\Snew(N)$ is nonzero,
$\Fclass$ is nonzero for every such pair.

We determine the levels at which $\Fclass$ vanishes by
combining the genus formula at small levels with a lower bound
for its first Fourier coefficient at all remaining levels.

\begin{corollary}\label{cor:nonzero}
For every pair satisfying \eqref{eq:level}, we have
\[
             \Fclass=0
             \quad\Longleftrightarrow\quad
             N\in\{4,9,16,25\}.
\]
\end{corollary}

\begin{proof}
Write $N=s^2$ as in \eqref{eq:level}.
For $2\leq s\leq5$, the genus formula
\cite[Proposition~6.1]{Stein} gives
\[
                         S_2(s^2)=0.
\]
The vanishing of $\Fclass$ at these levels therefore
follows from Theorem~\ref{thm:F}.

Suppose now that $s\geq6$. We shall show that
\[
                         b(1)>0.
\]
Taking $k=1$ in \eqref{eq:b}, we have $\sigma_1(1)=1$,
and the integers satisfying $r^2\leq4$ are
$r=0,\pm1,\pm2$. Hence
\[
 \sum_{r^2\leq4}\HN(4-r^2)
       =\HN(4)+2\HN(3)+2\HN(0).
\]
Moreover, the only ordered positive factorization
of $1$ is $a=b=1$. In particular, $a-b=0$, so every
divisibility condition in the cusp sum is satisfied.
It follows that
\begin{equation}\label{eq:b1initial}
\begin{aligned}
 b(1)
 ={}&2-\HN(4)-2\HN(3)-2\HN(0)\\
 &-\sum_{c\mid N_2}
       \varphi\bigl(u\gcd(c,N_2/c)\bigr).
\end{aligned}
\end{equation}

We first evaluate the cusp sum.
Since $N_2=v^2$ and $(u,v)=1$, the multiplicativity
of $\varphi$ gives
\[
\begin{aligned}
 &\sum_{c\mid N_2}
       \varphi\bigl(u\gcd(c,N_2/c)\bigr)\\
 &\qquad=\varphi(u)
       \sum_{c\mid v^2}\varphi\bigl(\gcd(c,v^2/c)\bigr)\\
 &\qquad=\varphi(u)
       \prod_{p^j\parallel v}
       \sum_{i=0}^{2j}
             \varphi\bigl(p^{\min(i,2j-i)}\bigr).
\end{aligned}
\]
For each $p^j\parallel v$, the exponents
$\min(i,2j-i)$, as $i$ runs from $0$ to $2j$,
are
\[
                   0,1,\ldots,j-1,j,j-1,\ldots,1,0.
\]
Consequently,
\[
\begin{aligned}
 \sum_{i=0}^{2j}
       \varphi\bigl(p^{\min(i,2j-i)}\bigr)
 &=2\sum_{i=0}^{j-1}\varphi(p^i)+\varphi(p^j)\\
 &=2p^{j-1}+p^j-p^{j-1}\\
 &=p^j+p^{j-1}\\
 &=\psi(p^j).
\end{aligned}
\]
Taking the product over all primes dividing $v$,
we obtain
\begin{equation}\label{eq:allcusps}
 \sum_{c\mid N_2}
       \varphi\bigl(u\gcd(c,N_2/c)\bigr)
             =\varphi(u)\psi(v).
\end{equation}

On the other hand, using \eqref{eq:H0} together with
$N_1=u^2$, $N_2=v^2$ and $s=uv$, we find that
\[
\begin{aligned}
 -12\HN(0)
 &=\varphi(N_1)\psi(N_2)\\
 &=\varphi(u^2)\psi(v^2)\\
 &=u\varphi(u)v\psi(v)\\
 &=s\varphi(u)\psi(v).
\end{aligned}
\]
Substituting this identity and \eqref{eq:allcusps}
into \eqref{eq:b1initial} gives
\[
 b(1)=2+\left(\frac{s}{6}-1\right)\varphi(u)\psi(v)
                 -2\HN(3)-\HN(4).
\]
Equivalently,
\begin{equation}\label{eq:first}
 6b(1)=12+(s-6)\varphi(u)\psi(v)
                  -12\HN(3)-6\HN(4).
\end{equation}

We next estimate the two remaining class numbers.
Since $-3$ and $-4$ are fundamental discriminants,
the terms involving $D/p^2$ in \eqref{eq:minus}
and \eqref{eq:plus} vanish for $D=3,4$ and every
prime $p$. Thus each prime dividing $s$ contributes
a local factor of the form
\[
                  \chi^2-\chi
                  \qquad\text{or}\qquad
                  \chi^2+\chi,
\]
according as it divides $N_1$ or $N_2$.
Since $\chi\in\{-1,0,1\}$, each such factor is
either zero or two.

Recalling that $H(3)=1/3$ and $H(4)=1/2$, we obtain
\[
 0\leq\HN(3)\leq\frac{2^{\omega(s)}}3,
 \qquad
 0\leq\HN(4)\leq\frac{2^{\omega(s)}}2.
\]
It follows that
\begin{equation}\label{eq:classbound}
\begin{aligned}
 12\HN(3)+6\HN(4)
 &\leq
 \left(\frac{12}{3}+\frac{6}{2}\right)2^{\omega(s)}\\
 &=7\cdot2^{\omega(s)}.
\end{aligned}
\end{equation}

For $s\geq13$, we claim that
\begin{equation}\label{eq:phibound}
             2^{\omega(s)}
             \leq\varphi(s)
             \leq\varphi(u)\psi(v).
\end{equation}
The second inequality follows immediately from
$(u,v)=1$ and $\varphi(v)\leq\psi(v)$.
For the first inequality, we have
\[
 \frac{\varphi(s)}{2^{\omega(s)}}
       =\prod_{p^j\parallel s}
                    \frac{p^{j-1}(p-1)}2.
\]
Every local factor is at least one, except when
$2\parallel s$, in which case the corresponding
factor is $1/2$.
If $2\parallel s$ and $s\geq13$, the odd integer
$s/2$ is greater than $3$. It therefore has either
a prime divisor $p\geq5$ or a prime power divisor
$3^j$ with $j\geq2$. In either case, one of the
remaining local factors is at least two.
This proves \eqref{eq:phibound}.

Combining \eqref{eq:first}, \eqref{eq:classbound}
and \eqref{eq:phibound}, we obtain
\[
\begin{aligned}
 6b(1)
 &\geq12+(s-6)\varphi(u)\psi(v)
                  -7\cdot2^{\omega(s)}\\
 &\geq12+(s-13)\varphi(u)\psi(v)\\
 &\geq12>0.
\end{aligned}
\]
Thus $b(1)>0$ for every $s\geq13$.

It remains to consider $6\leq s\leq12$.
We observe from \eqref{eq:minus} and \eqref{eq:plus}
that
\[
 \HN(3)=0\quad\text{if }3\mid s,
 \qquad
 \HN(4)=0\quad\text{if }2\mid s.
\]

If $s=6$ or $12$, both class numbers vanish and
\eqref{eq:first} gives
\[
             6b(1)=12+(s-6)\varphi(u)\psi(v)>0.
\]

If $s=10$, we have $\HN(4)=0$ and
\[
             12\HN(3)\leq4\cdot2^{\omega(10)}=16.
\]
Since $\varphi(u)\psi(v)\geq\varphi(10)=4$,
we obtain
\[
             6b(1)\geq12+4\cdot4-16=12>0.
\]

Finally, if $s\in\{7,8,9,11\}$, then $\omega(s)=1$.
It follows from \eqref{eq:classbound} that
\[
                   12\HN(3)+6\HN(4)\leq14.
\]
Since $\varphi(u)\psi(v)\geq\varphi(s)\geq4$,
we have
\[
             6b(1)\geq12+4(s-6)-14>0.
\]

We conclude that $b(1)>0$ for every $s\geq6$.
Hence $\Fclass$ is nonzero for every square level
$N\geq36$, which completes the proof.
\end{proof}

\begin{remark}\label{rem:dimensioninequality}
Taking $k=1$ in \eqref{eq:signedtrace} and observing
that $T_1$ is the identity operator, we obtain
\[
 b(1)=2\sum_{d\mid N_1}
       (-1)^{\Omega(d)}2^{\omega(d)}
                         \dim S_2(N/d).
\]
Thus the preceding proof also gives the inequality
\[
 \sum_{d\mid N_1}(-1)^{\Omega(d)}2^{\omega(d)}
                         \dim S_2(N/d)>0
\]
for every coprime factorization $N=N_1N_2=s^2$
with $s\geq6$.
\end{remark}

\subsection{The class-number series at \texorpdfstring{$z=0$}{z=0}}
\label{sec:specialization}

For a definite pair, the Jacobi theta average in
\cite[Theorem~3.1]{LWZ} specializes at $z=0$ to the holomorphic
modular form of weight two in \cite[(3.15)]{LWZ}.
Under \eqref{eq:level}, the reduced norm
on $M_2(\Q)$ is the determinant. Every order contains $mM_2(\Z)$
for some $m\geq1$, and hence contains infinitely many matrices
$\left(\begin{smallmatrix}0&jm\\0&0\end{smallmatrix}\right)$,
$j\in\Z$, of norm and trace zero. Each contributes $1$ to the
theta sum, so this sum diverges.

The class-number series
\begin{equation}\label{eq:jacobi}
 \sum_{\substack{n\geq0,\,r\in\Z\\r^2\leq4n}}
               \HN(4n-r^2)q^n e^{2\pi i r z}
\end{equation}
converges normally on compact subsets of $\HH\times\C$.
Indeed, \eqref{eq:lines} and \eqref{eq:switchH} give
$\HN(D)\ll_N H(D)\ll_N D$ for $D>0$ by counting reduced forms,
and $|r|\leq2\sqrt n$.

\begin{proposition}\label{prop:specialization}
There is no $G\in M_2(\Gamma_0(N))$ satisfying
\[
           [q^n]G=\sum_{r^2\leq4n}\HN(4n-r^2)
                     \qquad(n\geq1,\ (n,N)=1).
\]
In particular, \eqref{eq:jacobi} is not a holomorphic Jacobi form
of weight two and index one on $\Gamma_0(N)$.

For $(n,N)=1$, the class-number sum and the cusp sum subtracted
in \eqref{eq:b} add up to $2\sigma_1(n)-b(n)$. The generating
series of their sum over these indices is the modular form
\begin{equation}\label{eq:completedrestriction}
        2\sum_{\substack{n\geq1\\(n,N)=1}}\sigma_1(n)q^n-\Fclass
\end{equation}
with cuspidal component $-\Fclass$.
\end{proposition}

\begin{proof}
With $E_2(\tau)=1-24\sum_{n\geq1}\sigma_1(n)q^n$, the local
generating function of $\sigma_1$ gives
\[
 \sum_{\substack{n\geq1\\(n,N)=1}}\sigma_1(n)q^n
                   =-\frac1{24}\prod_{p\mid N}(1-V_p)(1-pV_p)E_2 .
\]
Writing $V_dh(\tau)=h(d\tau)$, expand
$\prod_{p\mid N}(1-V_p)(1-pV_p)=\sum_d c_dV_d$. Since $N$ is a square,
each $d$ with $c_d\neq0$ divides $\prod_{p\mid N}p^2$, hence
divides $N$. Also $\sum_d c_d/d=0$, as follows by replacing
each $V_p$ in the product by $1/p$. Thus
\[
 \sum_d c_d E_2(d\tau)
   =-\sum_{\substack{d\mid N\\d>1}}\frac{c_d}{d}
        \bigl(E_2(\tau)-dE_2(d\tau)\bigr).
\]
The differences on the right are Eisenstein series of weight
two at level $N$ \cite[Theorems~5.8 and~5.9]{Stein}.
Now \eqref{eq:b} and
Theorem~\ref{thm:F} prove the assertion about the corrected series.

Choose a prime $\ell\equiv1\pmod s$ by Dirichlet's theorem.
Since $\ell\nmid N$, the Hecke recurrence
$T_{\ell^{j+1}}=T_\ell T_{\ell^j}-\ell T_{\ell^{j-1}}$ for
$j\geq1$ and the identity $[q]T_mh=[q^m]h$ give, for any
$h\in M_2(\Gamma_0(N))$,
\begin{equation}\label{eq:recip}
  \sum_{j\geq0}([q^{\ell^j}]h)X^j
          =[q]\big(I-XT_\ell+\ell X^2I\big)^{-1}h .
\end{equation}
The inverse is taken on the finite-dimensional space $M_2(\Gamma_0(N))$.
Replacing $X$ by $1/(\ell X)$ multiplies this rational function by
$\ell X^2$. In particular, a pole at $1$ forces a pole at $1/\ell$.

Suppose that a form $G$ as in the proposition exists. Taking $h$ to be the form in
\eqref{eq:completedrestriction} minus $G$, we find that only
the cusp sum remains at $n=\ell^j$. Every factorization
$\ell^i\ell^{j-i}=\ell^j$ satisfies the congruence in \eqref{eq:b}
since $u\gcd(c,N_2/c)\mid s$. By \eqref{eq:allcusps} the left-hand
side of \eqref{eq:recip} is therefore
\[
 \varphi(u)\psi(v)\sum_{i,k\geq0}\ell^{\min(i,k)}X^{i+k}
        =\varphi(u)\psi(v)\frac{1+X}{(1-X)(1-\ell X^2)} .
\]
The equality follows by summing first over $\min(i,k)$. This
function has a pole at $1$ and is regular at $1/\ell$, a
contradiction. Specializing a holomorphic Jacobi form at $z=0$
gives a modular form of the same weight, which proves the assertion
about \eqref{eq:jacobi}.
\end{proof}

\section{Fourier coefficients of individual newforms}
\label{sec:separation}

We apply the separation argument of \cite[Section~5]{LWZ}
to the form constructed in Theorem~\ref{thm:F}.

\begin{proof}[Proof of Theorem~\ref{thm:coeff}]
Recall that
\[
             F=2\sum_{f\in\SN{N}}f+\Fold,
             \qquad \Fold\in\Sold(N),
\]
and consider the rational vector space
\[
             W=\operatorname{span}_{\Q}
                    \{T_mF:(m,N)=1\}.
\]
The coefficients of $F$ are rational by \eqref{eq:H0},
\eqref{eq:b} and Lemmas~\ref{lem:switchH} and~\ref{lem:classes}.
The Hecke multiplication rule shows that $W$ is stable under
all Hecke operators away from $N$.

In the newform decomposition of $F$
\cite[Theorem~9.4 and the discussion following its proof]{Stein},
we group together the translates of each normalized newform
of primitive level dividing $N$, as in \cite[(5.4)]{LWZ}.
For $(m,N)=1$, the operator $T_m$ acts on all the
translates of a given newform by the same eigenvalue.
Moreover, distinct newforms have distinct systems of
Hecke eigenvalues away from $N$ by multiplicity one.

For each pair of systems occurring in $F$, choose a $T_m$ that
distinguishes them. In a linear combination of these operators,
each coincidence of eigenvalues imposes one nontrivial linear
condition on the coefficients. We can choose integral coefficients
outside the resulting finite union of proper hyperplanes.
For the resulting operator, the eigenvalues on distinct components
of $F$ are distinct. Lagrange interpolation therefore recovers each
nonzero component from $F$. Conversely, every $T_mF$ with $(m,N)=1$
lies in their span. Thus the nonzero components form an eigenbasis
of $W\otimes_\Q\C$ for any separating operator $T$.

Let $f\in\SN{N}$ and let $\alpha_f$ be the eigenvalue
of $T$ on $f$. Since the component of $F$ attached to
$f$ is $2f$, the eigenvalue $\alpha_f$ is a simple
root of
\[
                    P(X)=\det(XI_W-T|_W).
\]
Put
\[
                    Q_{\alpha_f}(X)
                    =\frac{P(X)}{X-\alpha_f}.
\]
Then $Q_{\alpha_f}(\alpha_f)=P'(\alpha_f)\neq0$,
while $Q_{\alpha_f}$ vanishes at the eigenvalues of
all the other components of $F$. Thus polynomial
interpolation, as in \cite[(5.6) and~(5.9)]{LWZ}, gives
\[
             Q_{\alpha_f}(T)F
                  =2Q_{\alpha_f}(\alpha_f)f.
\]
In particular,
\begin{equation}\label{eq:interpolation}
             f=\frac{Q_{\alpha_f}(T)F}
                    {2Q_{\alpha_f}(\alpha_f)}.
\end{equation}

Since $T$ is an integral linear combination of Hecke
operators away from $N$, we have $\alpha_f\in K_f$.
Conversely, $P(X)\in\Q[X]$ and
$Q_{\alpha_f}(X)\in\Q(\alpha_f)[X]$.
Since $T$ preserves rational Fourier expansions,
\eqref{eq:interpolation} implies that
$K_f\subseteq\Q(\alpha_f)$. Hence
\[
                         K_f=\Q(\alpha_f).
\]

Finally, using the Hecke multiplication rule
\[
 T_iT_j=\sum_{d\mid(i,j)}d\,T_{ij/d^2},
                    \qquad (ij,N)=1,
\]
we may write
\[
 Q_{\alpha_f}(T)
 =\sum_{\substack{m\geq1\\(m,N)=1}}
                         c_{\alpha_f,m}T_m,
\]
with $c_{\alpha_f,m}\in K_f$ and only finitely many
nonzero terms. Taking the $n$th Fourier coefficient
in \eqref{eq:interpolation} and applying \eqref{eq:Hecke},
we obtain
\[
 a_n(f)=
 \frac{1}{2Q_{\alpha_f}(\alpha_f)}
 \sum_{\substack{m\geq1\\(m,N)=1}}
       c_{\alpha_f,m}
       \sum_{d\mid(m,n)}d\,b(mn/d^2).
\]
Substitution of \eqref{eq:b} proves the last assertion.
\end{proof}

To span the Hecke algebra away from $N$ on $S_2(N)$, Luo,
Wang and Zhou \cite[(5.2) and Lemma~5.1]{LWZ} use the bound
$\lceil\psi(L)/6\rceil$ at level $L=N\prod_{p\mid N}p$.
On $W$ we can work at level $N$ itself and take
\[
 B_N=\left\lfloor\frac{\psi(N)}6\right\rfloor.
\]
By \eqref{eq:Hecke} and the definition of $b(k)$, every element
of $W$ has zero Fourier coefficients at indices not prime to $N$.
In particular, $U_pW=0$ for $p\mid N$, so $W$ is stable under all
Hecke operators. For $0\neq h\in W$, the product of $h|_2\gamma$ over
$\gamma\in\Gamma_0(N)\backslash\SL_2(\Z)$ is a nonzero form of
level one and weight $2\psi(N)$. Its order at infinity is at
least that of $h$. The valence formula \cite[Theorem~2.11]{Stein}
therefore gives $\operatorname{ord}_\infty h\leq\psi(N)/6$. Thus the functionals
$[q^i]$ with $1\leq i\leq B_N$ and $(i,N)=1$ span $W^\vee$.
Applying the perfect pairing \eqref{eq:pairing} over $\Q$ to $W$,
we see that the corresponding $T_i$ span the Hecke algebra
away from $N$ on $W$.

Consequently, a basis of $W$ and the matrices of these
operators can be determined from the first $B_N$
Fourier coefficients of $T_iF$ and $T_iT_jF$ for
$i,j\leq B_N$ with $(ij,N)=1$. By \eqref{eq:Hecke},
these involve only the values $b(k)$ with
$k\leq B_N^3$. A separating operator can then be
found by testing integral linear combinations for
a squarefree characteristic polynomial, as in
\cite[Section~5.2]{LWZ}.

\section{The two newforms of level
\texorpdfstring{$144$}{144}}\label{sec:example}

We apply the method of Section~\ref{sec:separation}
to the two normalized newforms of primitive level $144$.
For each coprime factorization $144=N_1N_2$, let
$F=\Fclass$ and consider the space
\[
              W=\operatorname{span}_{\Q}
                       \{T_mF:(m,144)=1\}.
\]
Since $B_{144}=\lfloor\psi(144)/6\rfloor=48$, we may determine
a basis of $W$ by computing the first
$48$ Fourier coefficients of $T_iF$ for $i\leq48$
with $(i,144)=1$, using \eqref{eq:b} and \eqref{eq:Hecke}.

Consider the Hecke operator
\[
                         T=T_5+T_7+T_{11}.
\]
The table gives the characteristic polynomial
$P(X)=\det(XI_W-T|_W)$ for each pair. The middle column lists,
in order, the indices $i$ for which the $T_iF$ form the chosen
basis of $W$.
\[
\begin{array}{c|c|l}
 (N_1,N_2)&i&P(X)\\
 \hline
 (1,144)&1,5,7,11,13,19
       &(X^2-4)(X^2-16)(X^2-36)\\
 (9,16)&1,5,7,11
       &(X+2)(X^2-16)(X-6)\\
 (16,9)&1,5,7,13
       &(X^2-16)(X^2-36)\\
 (144,1)&1,5,7
       &(X^2-16)(X-6)
\end{array}
\]
Since all four characteristic polynomials are squarefree,
$T$ is a separating operator in each case.

We next identify the roots corresponding to the two
newforms of primitive level $144$.
By the genus formula and the dimension formula for the
newspace \cite[Propositions~6.1 and~6.4]{Stein}, we have
\[
                       \dim\Snew(144)=2.
\]
Applying \eqref{eq:trace} at the divisor levels and using the Hecke
multiplication rule and the newform decomposition, we obtain
the following traces on $\Snew(144)$.
\[
\begin{aligned}
 \Tr T&=10,       &\Tr(T^2)&=52,\\
 \Tr T_7&=4,      &\Tr(TT_7)&=16.
\end{aligned}
\]
Consequently, the characteristic polynomial of $T$
on the newspace is
\[
\begin{aligned}
 \det(XI-T|_{\Snew(144)})
 &=X^2-10X+\frac{10^2-52}{2}\\
 &=X^2-10X+24\\
 &=(X-4)(X-6).
\end{aligned}
\]
Let $f$ and $f'$ denote the normalized newforms
corresponding to the eigenvalues $4$ and $6$,
respectively. From the traces of $T_7$ and $TT_7$,
we obtain
\[
 \begin{cases}
 a_7(f)+a_7(f')=4,\\
 4a_7(f)+6a_7(f')=16.
 \end{cases}
\]
Solving these equations gives
\[
                   a_7(f)=4,\qquad a_7(f')=0.
\]

We first apply \eqref{eq:interpolation} to the pair
$(N_1,N_2)=(1,144)$.
With respect to the ordered basis
\[
               F,\ T_5F,\ T_7F,\ T_{11}F,\
               T_{13}F,\ T_{19}F,
\]
the matrix of $T$ is
\[
 \begin{pmatrix}
 0& 2&8& 8& 0&-16\\
 1& 0&0& 0&-2&  8\\
 1& 4&0& 4& 2&  0\\
 1& 0&0& 0&-2&  2\\
 0&-1&4&-4& 0& -8\\
 0& 2&0& 2& 0&  0
 \end{pmatrix}.
\]
Its characteristic polynomial is
\[
\begin{aligned}
 P(X)
 &=(X^2-4)(X^2-16)(X^2-36)\\
 &=X^6-56X^4+784X^2-2304.
\end{aligned}
\]
For the two roots $\alpha_f=4$ and $\alpha_{f'}=6$,
we have
\[
\begin{aligned}
 Q_4(X)
 &=\frac{P(X)}{X-4}\\
 &=(X+4)(X^2-4)(X^2-36),\\
 Q_6(X)
 &=\frac{P(X)}{X-6}\\
 &=(X+6)(X^2-4)(X^2-16).
\end{aligned}
\]
In particular,
\[
                  Q_4(4)=-1920,\qquad
                  Q_6(6)=7680.
\]

Since $F$ is the first element of the above basis,
evaluating these polynomials at the matrix of $T$
and taking the first column gives
\[
\begin{aligned}
 Q_4(T)F
 &=-480F-240T_7F-240T_{13}F\\
 &=-240(2I+T_7+T_{13})F,
\end{aligned}
\]
and
\[
\begin{aligned}
 Q_6(T)F
 ={}&960F+960T_5F+960T_7F\\
    &+480T_{11}F-480T_{13}F+480T_{19}F\\
 ={}&480(2I+2T_5+2T_7+T_{11}-T_{13}+T_{19})F.
\end{aligned}
\]

Substitution in \eqref{eq:interpolation} gives
\[
\begin{aligned}
 f
 &=\frac{Q_4(T)F}{2Q_4(4)}\\
 &=\frac1{16}(2I+T_7+T_{13})F,
\end{aligned}
\]
and
\[
\begin{aligned}
 f'
 &=\frac{Q_6(T)F}{2Q_6(6)}\\
 &=\frac1{32}
       (2I+2T_5+2T_7+T_{11}-T_{13}+T_{19})F.
\end{aligned}
\]

To see why these same operators work for all four pairs, consider
any normalized newform $h$ of primitive level $M\mid144$. On each
of its translates in $S_2(144)$, the operator $T_m$ with $(m,144)=1$
acts by $a_m(h)$. Hence \eqref{eq:traceform} for $(1,144)$ and the newform
decomposition \cite{AL,Li} give
\[
 F_{1,144}
 =2\sum_{M\mid144}\left(\sum_{d\mid144/M}1\right)
      \sum_{h\in\SN{M}}\prod_{p\mid144}(1-V_pU_p)h.
\]
Indeed, at each index $m$ prime to $144$ the trace counts
$a_m(h)$ once for each translate $h(d\tau)$ with $d\mid144/M$.
The product restricts the expansion of $h$ to such indices. This restriction commutes with every $T_m$ for
$(m,144)=1$ by \eqref{eq:Hecke} and preserves the first Fourier
coefficient, which is $1$. Thus every system of eigenvalues away
from $144$ occurs with a nonzero component in $F_{1,144}$.

Comparing components in the two formulas for $f$ and $f'$ now
shows that both Hecke combinations annihilate every translate
of every $h$ with $M<144$. By Theorem~\ref{thm:F}, changing the
pair changes $F$ only by an oldform. Consequently, for each of
the four pairs we have
\begin{equation}\label{eq:144operators}
\begin{aligned}
 16f&=(2I+T_7+T_{13})F,\\
 32f'&=(2I+2T_5+2T_7+T_{11}-T_{13}+T_{19})F.
\end{aligned}
\end{equation}

Taking Fourier coefficients in \eqref{eq:144operators} and applying
\eqref{eq:Hecke}, we obtain, for every $n\geq1$,
\begin{equation}\label{eq:144}
\begin{aligned}
 16a_n(f)
 &=2b(n)+b(7n)+7b(n/7)+b(13n)+13b(n/13),\\
 32a_n(f')
 &=2b(n)+2b(5n)+10b(n/5)+2b(7n)+14b(n/7)\\
 &\quad+b(11n)+11b(n/11)-b(13n)-13b(n/13)\\
 &\quad+b(19n)+19b(n/19).
\end{aligned}
\end{equation}

We finish by proving \eqref{eq:opening}. Take $(N_1,N_2)=(16,9)$
and suppose first that $(n,6)=1$. The first identity in
\eqref{eq:144} reads
\[
                  16a_n(f)=\sum_{(k,\lambda)}\lambda\,b(k),
\]
where $(k,\lambda)$ runs over the pairs specified after
\eqref{eq:opening}. Every such $k$ is prime to $144$. For $p=7,13$,
the divisor sum satisfies
\[
 \sigma_1(pn)+p\,\sigma_1(n/p)=(1+p)\sigma_1(n),
\]
where the second term is omitted if $p\nmid n$. Thus the
divisor sums in \eqref{eq:b} contribute
\[
 2\sum_{(k,\lambda)}\lambda\,\sigma_1(k)
    =2\bigl(2+(1+7)+(1+13)\bigr)\sigma_1(n)
    =48\sigma_1(n).
\]
For each $k$, the class-number sum in \eqref{eq:b} uses
$H^{(16,9)}$, and the cusp sum is precisely \eqref{eq:cusps144}.
Substituting both sums gives \eqref{eq:opening}. Finally, if
$(n,6)>1$, every term on the right of the first identity in
\eqref{eq:144} vanishes by the convention following \eqref{eq:b}.
This proves the asserted vanishing of $a_n(f)$.

\clearpage
\appendix
\section{Separating Hecke polynomials for square levels}
\label{sec:hecke-data}

Table~\ref{tab:hecke-data} lists the newform orbits in $\Fclass$
for the $44$ pairs satisfying \eqref{eq:level} with $N\leq400$
and $F\ne0$. The irreducible factors of $P(X)$ over $\Q$ appear
in the same order as the orbits. The supplementary tables cover
all $92$ pairs satisfying \eqref{eq:level} with $N\leq1024$.

As in Section~\ref{sec:example}, grouping the translates
in \eqref{eq:traceform} by primitive level gives
\[
 \frac{F}{2}=\sum_{M\mid N}
 \left(\sum_{d\mid\gcd(N_1,N/M)}(-1)^{\Omega(d)}2^{\omega(d)}
                \sum_{e\mid N/(dM)}1\right)
 \sum_{h\in\SN{M}}\prod_{p\mid N}(1-V_pU_p)h .
\]
The inner divisor sum counts the translates at level $N/d$.
For $p\mid N$ and $j=v_p(N/M)$, the local factor is $j+1$
if $p\mid N_2$ and
\[
  j+1+2\sum_{i=1}^j(-1)^i(j-i+1)=\frac{1+(-1)^j}{2}
        \qquad\text{if }p\mid N_1.
\]
Since $N$ is a square and the restriction preserves $[q]h=1$,
the orbit of $h$ occurs precisely when $v_p(M)$ is even for
every $p\mid N_1$. Thus one $T$ suffices for all pairs at level $N$.

We use Cremona labels \cite{Cremona} for rational orbits.
For the others, $M[i]$ denotes entry $i$ of
\texttt{mfeigenbasis(mfinit([M,2],0))} in PARI/GP 2.17.2
\cite{PARI}, counting rational orbits as well. We checked the
characteristic polynomials using modular symbols.

\begingroup
\renewcommand{\thetable}{\thesection.\arabic{table}}
\setlength{\LTcapwidth}{\textwidth}
\setlength{\tabcolsep}{3.0pt}
\renewcommand{\arraystretch}{1.00}
\footnotesize
\medmuskip=2.5mu
\thickmuskip=3.5mu
\thinmuskip=2.5mu
\begin{longtable}{@{}rclcl@{}}
\caption{Hecke data for the $44$ coprime pairs of square level $N\leq400$ with $\Fclass\neq0$.}
\label{tab:hecke-data}\\
\toprule
$N$ & $(N_1,N_2)$ & \makebox[100.0pt][l]{Newform orbits}
    & $T$ & \makebox[197.07pt][l]{$P(X)$}\\
\midrule
\endfirsthead
\multicolumn{5}{c}{Table~\thetable\ (continued)}\\[4pt]
\toprule
$N$ & $(N_1,N_2)$ & \makebox[100.0pt][l]{Newform orbits}
    & $T$ & \makebox[197.07pt][l]{$P(X)$}\\
\midrule
\endhead
\midrule
\multicolumn{5}{r@{}}{Continued on the next page}\\
\endfoot
\bottomrule
\endlastfoot
$36$ & $(1,36)$ & $36\mathrm{a}$ & $T_{5}$ &
    $X$\\
\addlinespace[0.8pt]
$36$ & $(4,9)$ & $36\mathrm{a}$ & $T_{5}$ &
    $X$\\
\addlinespace[0.8pt]
$36$ & $(9,4)$ & $36\mathrm{a}$ & $T_{5}$ &
    $X$\\
\addlinespace[0.8pt]
$36$ & $(36,1)$ & $36\mathrm{a}$ & $T_{5}$ &
    $X$\\
\addlinespace[2.4pt]
$49$ & $(1,49)$ & $49\mathrm{a}$ & $T_{3}$ &
    $X$\\
\addlinespace[0.8pt]
$49$ & $(49,1)$ & $49\mathrm{a}$ & $T_{3}$ &
    $X$\\
\addlinespace[2.4pt]
$64$ & $(1,64)$ & $32\mathrm{a},\,64\mathrm{a}$ & $T_{5}$ &
    $(X+2)(X-2)$\\
\addlinespace[0.8pt]
$64$ & $(64,1)$ & $64\mathrm{a}$ & $T_{5}$ &
    $X-2$\\
\addlinespace[2.4pt]
$81$ & $(1,81)$ & $27\mathrm{a},\,81[1]$ & $T_{2}$ &
    $X(X^{2}-3)$\\
\addlinespace[0.8pt]
$81$ & $(81,1)$ & $81[1]$ & $T_{2}$ &
    $X^{2}-3$\\
\addlinespace[2.4pt]
$100$ & $(1,100)$ & $20\mathrm{a},\,50\mathrm{a},\,50\mathrm{b},\,100\mathrm{a}$ & $T_{3}$ &
    $(X+2)(X-1)(X+1)(X-2)$\\
\addlinespace[0.8pt]
$100$ & $(4,25)$ & $20\mathrm{a},\,100\mathrm{a}$ & $T_{3}$ &
    $(X+2)(X-2)$\\
\addlinespace[0.8pt]
$100$ & $(25,4)$ & $50\mathrm{a},\,50\mathrm{b},\,100\mathrm{a}$ & $T_{3}$ &
    $(X-1)(X+1)(X-2)$\\
\addlinespace[0.8pt]
$100$ & $(100,1)$ & $100\mathrm{a}$ & $T_{3}$ &
    $X-2$\\
\addlinespace[2.4pt]
$121$ & $(1,121)$ & $11\mathrm{a},\,121\mathrm{a},\,121\mathrm{b}$ & $T_{2}$ &
    $(X+2)(X+1)X$\\*
 &  & $121\mathrm{c},\,121\mathrm{d}$ &  &
    $\times{}(X-1)(X-2)$\\
\addlinespace[0.8pt]
$121$ & $(121,1)$ & $121\mathrm{a},\,121\mathrm{b},\,121\mathrm{c},\,121\mathrm{d}$ & $T_{2}$ &
    $(X+1)X(X-1)(X-2)$\\
\addlinespace[2.4pt]
$144$ & $(1,144)$ & $24\mathrm{a},\,36\mathrm{a},\,48\mathrm{a}$ & $T_{5}+T_{7}+T_{11}$ &
    $(X-2)(X+4)(X+6)$\\*
 &  & $72\mathrm{a},\,144\mathrm{a},\,144\mathrm{b}$ &  &
    $\times{}(X+2)(X-4)(X-6)$\\
\addlinespace[0.8pt]
$144$ & $(9,16)$ & $36\mathrm{a},\,72\mathrm{a},\,144\mathrm{a},\,144\mathrm{b}$ & $T_{5}+T_{7}+T_{11}$ &
    $(X+4)(X+2)(X-4)(X-6)$\\
\addlinespace[0.8pt]
$144$ & $(16,9)$ & $36\mathrm{a},\,48\mathrm{a},\,144\mathrm{a},\,144\mathrm{b}$ & $T_{5}+T_{7}+T_{11}$ &
    $(X+4)(X+6)(X-4)(X-6)$\\
\addlinespace[0.8pt]
$144$ & $(144,1)$ & $36\mathrm{a},\,144\mathrm{a},\,144\mathrm{b}$ & $T_{5}+T_{7}+T_{11}$ &
    $(X+4)(X-4)(X-6)$\\
\addlinespace[2.4pt]
$169$ & $(1,169)$ & $169[1],\,169[2],\,169[3]$ & $T_{2}$ &
    $(X^{2}-3)(X^{3}-2X^{2}-X+1)(X^{3}+2X^{2}-X-1)$\\
\addlinespace[0.8pt]
$169$ & $(169,1)$ & $169[1],\,169[2],\,169[3]$ & $T_{2}$ &
    $(X^{2}-3)(X^{3}-2X^{2}-X+1)(X^{3}+2X^{2}-X-1)$\\
\addlinespace[2.4pt]
$196$ & $(1,196)$ & $14\mathrm{a},\,49\mathrm{a},\,98\mathrm{a},\,98[2]$ & $T_{3}$ &
    $(X+2)X(X-2)(X^{2}-2)$\\*
 &  & $196\mathrm{a},\,196\mathrm{b},\,196[3]$ &  &
    $\times{}(X+1)(X-1)(X^{2}-8)$\\
\addlinespace[0.8pt]
$196$ & $(4,49)$ & $49\mathrm{a},\,196\mathrm{a},\,196\mathrm{b},\,196[3]$ & $T_{3}$ &
    $X(X+1)(X-1)(X^{2}-8)$\\
\addlinespace[0.8pt]
$196$ & $(49,4)$ & $49\mathrm{a},\,98\mathrm{a},\,98[2]$ & $T_{3}$ &
    $X(X-2)(X^{2}-2)$\\*
 &  & $196\mathrm{a},\,196\mathrm{b},\,196[3]$ &  &
    $\times{}(X+1)(X-1)(X^{2}-8)$\\
\addlinespace[0.8pt]
$196$ & $(196,1)$ & $49\mathrm{a},\,196\mathrm{a},\,196\mathrm{b},\,196[3]$ & $T_{3}$ &
    $X(X+1)(X-1)(X^{2}-8)$\\
\addlinespace[2.4pt]
$225$ & $(1,225)$ & $15\mathrm{a},\,45\mathrm{a},\,75\mathrm{a},\,75\mathrm{b}$ & $T_{17}+T_{43}$ &
    $(X-6)(X-2)(X-3)(X+6)$\\*
 &  & $75\mathrm{c},\,225\mathrm{a},\,225\mathrm{b},\,225\mathrm{c}$ &  &
    $\times{}(X+3)(X+5)(X-5)(X+2)$\\*
 &  & $225\mathrm{d},\,225\mathrm{e},\,225[6]$ &  &
    $\times{}(X-1)(X+1)(X^{2}-20)$\\
\addlinespace[0.8pt]
$225$ & $(9,25)$ & $45\mathrm{a},\,225\mathrm{a},\,225\mathrm{b},\,225\mathrm{c}$ & $T_{17}+T_{43}$ &
    $(X-2)(X+5)(X-5)(X+2)$\\*
 &  & $225\mathrm{d},\,225\mathrm{e},\,225[6]$ &  &
    $\times{}(X-1)(X+1)(X^{2}-20)$\\
\addlinespace[0.8pt]
$225$ & $(25,9)$ & $75\mathrm{a},\,75\mathrm{b},\,75\mathrm{c},\,225\mathrm{a},\,225\mathrm{b}$ & $T_{17}+T_{43}$ &
    $(X-3)(X+6)(X+3)(X+5)(X-5)$\\*
 &  & $225\mathrm{c},\,225\mathrm{d},\,225\mathrm{e},\,225[6]$ &  &
    $\times{}(X+2)(X-1)(X+1)(X^{2}-20)$\\
\addlinespace[0.8pt]
$225$ & $(225,1)$ & $225\mathrm{a},\,225\mathrm{b},\,225\mathrm{c}$ & $T_{17}+T_{43}$ &
    $(X+5)(X-5)(X+2)$\\*
 &  & $225\mathrm{d},\,225\mathrm{e},\,225[6]$ &  &
    $\times{}(X-1)(X+1)(X^{2}-20)$\\
\addlinespace[2.4pt]
$256$ & $(1,256)$ & $32\mathrm{a},\,64\mathrm{a},\,128\mathrm{a},\,128\mathrm{b}$ & $T_{3}+3T_{5}$ &
    $(X+6)(X-6)(X+8)(X-4)$\\*
 &  & $128\mathrm{c},\,128\mathrm{d},\,256\mathrm{a},\,256\mathrm{b}$ &  &
    $\times{}(X+4)(X-8)(X+2)(X+12)$\\*
 &  & $256\mathrm{c},\,256\mathrm{d},\,256[5]$ &  &
    $\times{}(X-12)(X-2)(X^{2}-8)$\\
\addlinespace[0.8pt]
$256$ & $(256,1)$ & $64\mathrm{a},\,256\mathrm{a},\,256\mathrm{b}$ & $T_{3}+3T_{5}$ &
    $(X-6)(X+2)(X+12)$\\*
 &  & $256\mathrm{c},\,256\mathrm{d},\,256[5]$ &  &
    $\times{}(X-12)(X-2)(X^{2}-8)$\\
\addlinespace[2.4pt]
$289$ & $(1,289)$ & $17\mathrm{a},\,289\mathrm{a},\,289[2],\,289[3]$ & $T_{7}$ &
    $(X-4)(X+4)(X^{2}-3X-1)(X^{2}+3X-1)$\\*
 &  & $289[4],\,289[5],\,289[6]$ &  &
    $\times{}(X^{3}-3X-1)(X^{3}-3X+1)(X^{4}-8X^{2}+8)$\\
\addlinespace[0.8pt]
$289$ & $(289,1)$ & $289\mathrm{a},\,289[2],\,289[3]$ & $T_{7}$ &
    $(X+4)(X^{2}-3X-1)(X^{2}+3X-1)$\\*
 &  & $289[4],\,289[5],\,289[6]$ &  &
    $\times{}(X^{3}-3X-1)(X^{3}-3X+1)(X^{4}-8X^{2}+8)$\\
\addlinespace[2.4pt]
$324$ & $(1,324)$ & $27\mathrm{a},\,36\mathrm{a},\,54\mathrm{a},\,54\mathrm{b}$ & $3T_{7}+2T_{29}$ &
    $(X+3)(X+12)(X-9)(X+15)$\\*
 &  & $81[1],\,108\mathrm{a},\,162\mathrm{a}$ &  &
    $\times{}(X^{2}-12X+24)(X-15)(X-6)$\\*
 &  & $162\mathrm{b},\,162\mathrm{c},\,162\mathrm{d}$ &  &
    $\times{}(X-18)(X+6)(X+30)$\\*
 &  & $324\mathrm{a},\,324\mathrm{b},\,324\mathrm{c},\,324\mathrm{d}$ &  &
    $\times{}(X-3)(X-12)(X+9)X$\\
\addlinespace[0.8pt]
$324$ & $(4,81)$ & $27\mathrm{a},\,36\mathrm{a},\,81[1],\,108\mathrm{a}$ & $3T_{7}+2T_{29}$ &
    $(X+3)(X+12)(X^{2}-12X+24)(X-15)$\\*
 &  & $324\mathrm{a},\,324\mathrm{b},\,324\mathrm{c},\,324\mathrm{d}$ &  &
    $\times{}(X-3)(X-12)(X+9)X$\\
\addlinespace[0.8pt]
$324$ & $(81,4)$ & $36\mathrm{a},\,81[1],\,162\mathrm{a}$ & $3T_{7}+2T_{29}$ &
    $(X+12)(X^{2}-12X+24)(X-6)$\\*
 &  & $162\mathrm{b},\,162\mathrm{c},\,162\mathrm{d}$ &  &
    $\times{}(X-18)(X+6)(X+30)$\\*
 &  & $324\mathrm{a},\,324\mathrm{b},\,324\mathrm{c},\,324\mathrm{d}$ &  &
    $\times{}(X-3)(X-12)(X+9)X$\\
\addlinespace[0.8pt]
$324$ & $(324,1)$ & $36\mathrm{a},\,81[1],\,324\mathrm{a}$ & $3T_{7}+2T_{29}$ &
    $(X+12)(X^{2}-12X+24)(X-3)$\\*
 &  & $324\mathrm{b},\,324\mathrm{c},\,324\mathrm{d}$ &  &
    $\times{}(X-12)(X+9)X$\\
\addlinespace[2.4pt]
$361$ & $(1,361)$ & $19\mathrm{a},\,361\mathrm{a},\,361\mathrm{b},\,361[3]$ & $T_{2}-T_{3}$ &
    $(X-2)X(X+2)(X^{2}+2X-4)$\\*
 &  & $361[4],\,361[5],\,361[6]$ &  &
    $\times{}(X^{2}-2X-4)(X^{2}+4X-1)(X^{2}-4X-1)$\\*
 &  & $361[7],\,361[8],\,361[9]$ &  &
    $\times{}(X^{3}-3X-1)(X^{3}-3X+1)(X^{4}-20X^{2}+80)$\\
\addlinespace[0.8pt]
$361$ & $(361,1)$ & $361\mathrm{a},\,361\mathrm{b},\,361[3]$ & $T_{2}-T_{3}$ &
    $X(X+2)(X^{2}+2X-4)$\\*
 &  & $361[4],\,361[5],\,361[6]$ &  &
    $\times{}(X^{2}-2X-4)(X^{2}+4X-1)(X^{2}-4X-1)$\\*
 &  & $361[7],\,361[8],\,361[9]$ &  &
    $\times{}(X^{3}-3X-1)(X^{3}-3X+1)(X^{4}-20X^{2}+80)$\\
\addlinespace[2.4pt]
$400$ & $(1,400)$ & $20\mathrm{a},\,40\mathrm{a},\,50\mathrm{a},\,50\mathrm{b}$ & $T_{19}+T_{43}$ &
    $(X+14)(X+4)(X-1)(X-9)$\\*
 &  & $80\mathrm{a},\,80\mathrm{b},\,100\mathrm{a},\,200\mathrm{a}$ &  &
    $\times{}(X-4)(X-14)(X-6)(X-5)$\\*
 &  & $200\mathrm{b},\,200\mathrm{c},\,200\mathrm{d},\,200\mathrm{e}$ &  &
    $\times{}(X-2)(X-12)(X+10)(X+3)$\\*
 &  & $400\mathrm{a},\,400\mathrm{b},\,400\mathrm{c},\,400\mathrm{d}$ &  &
    $\times{}(X+12)(X+9)(X+1)(X+2)$\\*
 &  & $400\mathrm{e},\,400\mathrm{f},\,400\mathrm{g},\,400\mathrm{h}$ &  &
    $\times{}(X+6)(X-10)(X+5)(X-3)$\\
\addlinespace[0.8pt]
$400$ & $(16,25)$ & $20\mathrm{a},\,80\mathrm{a},\,80\mathrm{b},\,100\mathrm{a}$ & $T_{19}+T_{43}$ &
    $(X+14)(X-4)(X-14)(X-6)$\\*
 &  & $400\mathrm{a},\,400\mathrm{b},\,400\mathrm{c},\,400\mathrm{d}$ &  &
    $\times{}(X+12)(X+9)(X+1)(X+2)$\\*
 &  & $400\mathrm{e},\,400\mathrm{f},\,400\mathrm{g},\,400\mathrm{h}$ &  &
    $\times{}(X+6)(X-10)(X+5)(X-3)$\\
\addlinespace[0.8pt]
$400$ & $(25,16)$ & $50\mathrm{a},\,50\mathrm{b},\,100\mathrm{a},\,200\mathrm{a}$ & $T_{19}+T_{43}$ &
    $(X-1)(X-9)(X-6)(X-5)$\\*
 &  & $200\mathrm{b},\,200\mathrm{c},\,200\mathrm{d},\,200\mathrm{e}$ &  &
    $\times{}(X-2)(X-12)(X+10)(X+3)$\\*
 &  & $400\mathrm{a},\,400\mathrm{b},\,400\mathrm{c},\,400\mathrm{d}$ &  &
    $\times{}(X+12)(X+9)(X+1)(X+2)$\\*
 &  & $400\mathrm{e},\,400\mathrm{f},\,400\mathrm{g},\,400\mathrm{h}$ &  &
    $\times{}(X+6)(X-10)(X+5)(X-3)$\\
\addlinespace[0.8pt]
$400$ & $(400,1)$ & $100\mathrm{a},\,400\mathrm{a},\,400\mathrm{b}$ & $T_{19}+T_{43}$ &
    $(X-6)(X+12)(X+9)$\\*
 &  & $400\mathrm{c},\,400\mathrm{d},\,400\mathrm{e}$ &  &
    $\times{}(X+1)(X+2)(X+6)$\\*
 &  & $400\mathrm{f},\,400\mathrm{g},\,400\mathrm{h}$ &  &
    $\times{}(X-10)(X+5)(X-3)$\\
\end{longtable}
\endgroup

\clearpage
\section*{AI Declaration}
The original ideas and concepts of this work, as well as the formulation of the research problem are due to the authors. 
During the preparation of this paper, the authors used GPT(OpenAI) to assist with mathematical derivations, computational verification and language editing.

\end{document}